\documentclass[a4paper,11pt]{article}
\usepackage[margin=2.7cm]{geometry}
\usepackage{amsmath,amssymb,amsthm,mathtools,mathrsfs}
\usepackage[numbers,sort&compress]{natbib}
\usepackage[hidelinks]{hyperref}
\allowdisplaybreaks[1]
\numberwithin{equation}{section}
\newtheorem{theorem}{Theorem}[section]
\newtheorem{lemma}[theorem]{Lemma}
\newtheorem{proposition}[theorem]{Proposition}
\newtheorem{corollary}[theorem]{Corollary}
\theoremstyle{remark}
\newtheorem*{remark}{Remark}
\newcommand{\one}{\mathbf1}
\newcommand{\Res}{\operatorname{Res}}
\newcommand{\wt}{\operatorname{wt}}
\title{Rationality and higher Zhu algebras of $L(\frac12,0)$ in characteristic $7$}
\author{Haihua Huang\\[0.4em]{\small\texttt{hoiwaa@163.com}}}
\date{}
\begin{document}
\maketitle
\begin{abstract}
Let $k=\mathbb F_7$ and let $V=L(\frac12,0)_k$ be the simple graded quotient of the Virasoro vacuum vertex operator algebra of central charge $\frac12$. We prove that $V$ is rational and determine two versions of its higher Zhu algebras. For each nonnegative integer $n$, $\widetilde A_n(V)$ is a direct product of endomorphism algebras, one for each nonzero homogeneous subspace in relative degrees $0$ through $n$ of the two irreducible admissible modules. For $n<7$, the natural map from $A_n(V)$ to $\widetilde A_n(V)$ is an isomorphism. For $n\geq7$, its kernel consists of the off-diagonal blocks and has square zero. Each such block consists of linear maps between two distinct homogeneous subspaces of the same irreducible module. Their degrees are congruent modulo $7$. The main step is to prove that the module induced from the top level of highest weight $4$ is irreducible. We use level-one representations of affine $G_2$ and vertex operators on root lattices to bound the relative degrees that can occur at a given Cartan weight.
\end{abstract}


\section{Introduction}

Zhu \citep{Zhu} described the top levels of irreducible modules for a vertex operator algebra in terms of irreducible modules for the original Zhu algebra $A(V)$. Dong, Li and Mason \citep{DLM} extended this construction to a sequence of associative algebras that act on the homogeneous subspaces of admissible modules in low degrees. Dong and Ren \citep{DRZ} developed the corresponding theory in positive characteristic, and Ren \citep{Ren} studied the higher Zhu algebras. For M\"obius vertex algebras with suitable gradings, Griffin \citep{Griffin} gave a criterion for rationality in terms of higher Zhu algebras and mode transition algebras. We apply this criterion to the Virasoro vertex operator algebra $L(\frac12,0)$ in characteristic $7$.

Let $F$ be a field of characteristic different from $2$. Dong and Ren \citep{DR} studied modules for the Virasoro vertex operator algebra $L(\frac12,0)_F$ using highest weight representations of the Virasoro algebra. In characteristic different from $7$, they realized $L(\frac12,0)_F$ as the even part of the vertex operator superalgebra constructed from the Clifford algebra associated to a one-dimensional space. They proved rationality and classified the three irreducible admissible modules, whose highest weights are $0,\frac12,\frac1{16}$. In characteristic $7$, the Virasoro element generates a proper subalgebra of the even part. Indeed, the linear system used to span the weight-$4$ subspace in their proof has determinant $-7$, which vanishes in this characteristic. The weights $\frac12$ and $\frac1{16}$ both become $4$ in $F$, and the Virasoro vacuum module has a singular vector of weight $4$. Dong and Ren \citep{DR} classified the two irreducible admissible modules in this case. The remaining question is whether every admissible module is completely reducible. Dong, Lam and Ren \citep{DLR24} studied the full even part of the Clifford vertex operator superalgebra and its irreducible modules in characteristic $7$. We consider the simple graded quotient of the subalgebra generated by the Virasoro element.

Jiao, Li and Mu \citep{JLM} studied restricted Virasoro vertex algebras defined by relations from the $p$-center. They determined the corresponding Zhu algebras and classified the irreducible graded modules. Griffin \citep{Griffin} showed that the Zhu algebra of such a vertex algebra can be semisimple even when its category of admissible modules is not. Thus semisimplicity of the Zhu algebra alone does not settle the rationality question.

Let $k=\mathbb F_7$ and $V=L(\frac12,0)_k$. Theorem~\ref{thm:rational} proves that $V$ is rational. Its two irreducible admissible modules are $V$ and the module $M=L(\frac12,4)_k$ of highest weight $4$. The modules induced from their one-dimensional top levels are irreducible. For $S\in\{V,M\}$, let $S(j)$ denote its homogeneous subspace of relative degree $j$, with the top level in degree zero. For every $n\geq0$ the theorem gives
\[
 \widetilde A_n(V)\cong
 \prod\limits_{\substack{S\in\{V,M\},\,0\le j\le n\\S(j)\ne0}}
 \operatorname{End}_k S(j).
\]

For the quotient $A_n(V)$ defined with the nonnegative parameters in the proof of Ren \citep{Ren}, Theorem~\ref{thm:first-order-matrices} gives the blocks $\operatorname{Hom}_k(S(j),S(i))$ for $0\le i,j\le n$ with $i\equiv j\pmod7$. The multiplication is $(XY)_{S,i,j}=X_{S,i,i}Y_{S,i,j}$. Thus $A_n(V)\cong\widetilde A_n(V)$ for $n<7$, and for $n\geq7$ the off-diagonal blocks form the nonzero kernel of the natural surjection, with square zero. The vacuum class is a left identity, and right multiplication by it is the projection onto the diagonal blocks. Already at $n=7$, Proposition~\ref{prop:first-order-boundary} shows directly that $[\omega*_7\one]\ne[\omega]$, where $\omega$ is the Virasoro element and $\one$ is the vacuum vector. The class of the vacuum is therefore not a right identity, contrary to the assertion of Ren for this quotient.

The key step is to prove the irreducibility of the module induced from the top level of highest weight $4$. We separate the Clifford modes by their indices modulo $7$. This realizes the two cyclic Virasoro modules as level-one modules for the affine Lie algebra associated to the split Lie algebra of type $G_2$. We use vertex operators on the root lattices $A_2$ and $A_5$ to define a new action on each weak module. Under the pullback in Lemma~\ref{lem:shift}, the action on the irreducible quotient of highest weight $4$ becomes the vacuum action. To lift its vacuum vector to the induced module, it suffices to check that finitely many affine modes annihilate the lift. If an image under one of the remaining modes for a short root were nonzero, its Cartan weight would give a lower bound strictly greater than the degree prescribed by the mode. Hence the remaining modes also annihilate the lift.

\section{Preliminaries}

\subsection{Weak modules, admissible gradings and translation operators}

Throughout the paper, $k=\mathbb F_7$. Let $V=L(\frac12,0)_k$ be the Virasoro vertex operator algebra constructed below, with its nonnegative integer grading. We denote the vacuum vector by $\one$ and the Virasoro element by $\omega$, and write
\[
 Y(a,z)=\sum\limits_{m\in\mathbb Z}a_mz^{-m-1},
 \qquad Y(\omega,z)=\sum\limits_{m\in\mathbb Z}L(m)z^{-m-2}.
\]
We call $a_m$ the $m$th mode of $a$. For homogeneous $a$, let $\wt(a)$ be its integer weight.

Following Dong and Ren \citep{DR}, we define a weak $V$-module to be a vector space $N$ over $k$ with a linear map $a\mapsto Y_N(a,z)=\sum\limits_m a_m z^{-m-1}$. For each $a\in V$ and $u\in N$, the following conditions hold: $a_m u=0$ for sufficiently large $m$, $Y_N(\one,z)=\mathrm{Id}_N$, and the Jacobi identity
\begin{align*}
 &z_0^{-1}\delta\left(\frac{z_1-z_2}{z_0}\right)Y_N(a,z_1)Y_N(b,z_2)
 -z_0^{-1}\delta\left(\frac{z_2-z_1}{-z_0}\right)Y_N(b,z_2)Y_N(a,z_1)\\
 &\hspace{2em}=z_2^{-1}\delta\left(\frac{z_1-z_0}{z_2}\right)
     Y_N(Y(a,z_0)b,z_2)
\end{align*}
for all $a,b\in V$. Here $\delta(z)=\sum\limits_{m\in\mathbb Z}z^m$, and we expand binomial expressions in nonnegative powers of the second variable. In the presence of lower truncation and the vacuum axiom, the Jacobi identity is equivalent to locality and weak associativity. Locality means that for each $a,b$ there is an $r\geq0$ such that $(z_1-z_2)^r[Y_N(a,z_1),Y_N(b,z_2)]=0$. Weak associativity means that, for each $u\in N$ and sufficiently large $l$, multiplication by $(z_0+z_2)^l$ makes the formal expansions of $Y_N(a,z_0+z_2)Y_N(b,z_2)u$ and $Y_N(Y(a,z_0)b,z_2)u$ equal.

A weak module $N$ is called admissible if it has a decomposition $N=\bigoplus_{d\geq0}N(d)$ such that for each homogeneous $a$,
\[
 a_m N(d)\subseteq N(d+\wt(a)-m-1),
\]
where $N(d)=0$ for $d<0$. An admissible module is irreducible if its only graded submodules are zero and the module itself. In discussing isomorphism classes, we shift the grading so that the first nonzero homogeneous subspace is in degree $0$. We call the degree in this grading the relative degree. We call $V$ rational if every admissible module is a direct sum of irreducible admissible modules.

For $r\geq0$, define the $r$th Hasse derivative $\partial_z^{(r)}$ and the $r$th divided power $D^{(r)}$ of the translation operator by
\[
 \partial_z^{(r)}z^m=\binom mr z^{m-r},
 \qquad D^{(r)}a=a_{-r-1}\one .
\]
Thus $Y(a,z)\one=\sum\limits_{r\geq0}z^rD^{(r)}a$, where $D^{(0)}=\mathrm{Id}_V$ and $D^{(1)}=L(-1)$. The Jacobi identity for a module and the vacuum axiom give
\[
 Y_N(D^{(r)}a,z)=\partial_z^{(r)}Y_N(a,z),
 \qquad D^{(r)}D^{(s)}=\binom{r+s}{r}D^{(r+s)}.
\]
The last equality follows by taking coefficients in $D(u)D(v)=D(u+v)$, where $D(u)=\sum\limits_{r\geq0}u^rD^{(r)}$.

\subsection{Virasoro vacuum modules and the Zhu algebra}

Let $\mathrm{Vir}_k$ be the Virasoro Lie algebra with basis $L(m)$ ($m\in\mathbb Z$) and central element $\mathbf c$, and with bracket
\[
 [L(m),L(n)]=(m-n)L(m+n)+
 \delta_{m+n,0}\frac{m^3-m}{12}\mathbf c .
\]
For $c,h\in k$, let $\mathrm{Vir}_{\geq0}$ be the subalgebra spanned by $L(m)$ for $m\geq0$. Let $k_{c,h}$ be the one-dimensional module for $\mathrm{Vir}_{\geq0}+k\mathbf c$ on which $L(m)$ for $m>0$ acts as zero, and $L(0)$ and $\mathbf c$ act as $h$ and $c$, respectively. The Verma module
\[
 V(c,h)_k=
 U(\mathrm{Vir}_k)\otimes_{U(\mathrm{Vir}_{\geq0}+k\mathbf c)} k_{c,h}
\]
has highest weight vector $v_{c,h}=1\otimes1$ and integer grading given by $\deg L(-m)=m$ and $\deg v_{c,h}=0$. By the PBW theorem, the degree-zero subspace is one-dimensional. The sum of all proper graded submodules has zero intersection with this subspace and is therefore the unique maximal graded submodule. We denote the quotient by $L(c,h)_k$. A nonzero homogeneous vector of positive degree is called singular if $L(m)$ annihilates it for every $m>0$.

Dong and Ren \citep{DR} constructed the vacuum vertex operator algebra by imposing the vacuum relation on the Virasoro Verma module. For $c=\tfrac12$, the resulting vacuum vertex operator algebra is
\[
 \bar V(c,0)_k=V(c,0)_k\big/U(\mathrm{Vir}_k)L(-1)v_{c,0}.
\]
Its vacuum vector $\one$ is the image of $v_{c,0}$, and its Virasoro element is $\omega=L(-2)\one$. The simple graded quotient is $V=L(\frac12,0)_k$.

Following Dong and Ren \citep{DRZ}, we write $A(V)=A_0(V)$ for the Zhu algebra of $V$. Let $O(V)$ be spanned by $L(-1)a+\wt(a)a$ and
\[
 \Res_z\frac{(1+z)^{\wt(a)+s}}{z^{2+t}}Y(a,z)b,
 \qquad 0\leq s\leq t ,
\]
where $a$ is homogeneous, $b\in V$, and $s,t$ are nonnegative integers. The product on $A(V)=V/O(V)$ is induced by
\[
 a*_0 b=\Res_z\frac{(1+z)^{\wt(a)}}{z}Y(a,z)b
\]
For homogeneous $a$, write $o(a)=a_{\wt(a)-1}$ for its zero mode. Extend this assignment linearly to $V$. If $N$ is an admissible $V$-module, then its top level $N(0)$ is an $A(V)$-module under $a+O(V)\mapsto o(a)|_{N(0)}$. To apply results stated over an algebraically closed field, we first extend scalars to the algebraic closure $\overline k$ of $k$. Since the generators and the product are compatible with this extension, the identities for the quotient and its action also hold over $k$.

\subsection{Definition of the higher Zhu algebras}\label{sec:convention}

We use the nonnegative parameters in the proof of Ren \citep{Ren}; see the remark after Proposition~\ref{prop:first-order-boundary}. Let $n\geq0$, let $a\in V$ be homogeneous, and let $b\in V$. Define
\begin{equation}\label{eq:zhu-circle-op}
 a\circ_{n,t}^{s}b=\Res_z
   \frac{(1+z)^{\wt(a)+n+s}}{z^{2n+2+t}}Y(a,z)b,
 \qquad 0\leq s\leq t .
\end{equation}
Both Ren \citep{Ren} and Griffin \citep{Griffin} use the vectors in \eqref{eq:zhu-circle-op} in their definitions:
\begin{equation}\label{eq:zhu-defining-subspaces}
\begin{aligned}
 O_n(V)
   &=\operatorname{span}_k\!\left\{
       a\circ_{n,t}^{s}b,\; D^{(1)}a+\wt(a)a
     \right\},\\
 \widetilde O_n(V)
   &=\operatorname{span}_k\!\left\{
       a\circ_{n,t}^{s}b,\; D^{(r)}a-\binom{-\wt(a)}{r}a
     \right\}.
\end{aligned}
\end{equation}
For fixed $n$, the spans are taken over all homogeneous $a\in V$, all $b\in V$, all integers $0\leq s\leq t$, and all positive integers $r$.
Set $A_n(V)=V/O_n(V)$ and $\widetilde A_n(V)=V/\widetilde O_n(V)$. The product on $\widetilde A_n(V)$ is induced by
\begin{equation}\label{eq:zhu-multiplication}
 a*_n b=
 \sum\limits_{j=0}^{n}(-1)^j\binom{n+j}{n}
   \Res_z\frac{(1+z)^{\wt(a)+n}}{z^{n+j+1}}Y(a,z)b .
\end{equation}
Expanding the numerator in \eqref{eq:zhu-circle-op} shows that the vectors with $s=0$ already span the vectors for all $s,t$.

For a weak module $N$, set
\[
 \Omega_n(N)=
 \{u\in N:\ a_mu=0\ \text{for all homogeneous }a\in V
                 \text{ and all }m\geq\wt(a)+n\}.
\]
Griffin \citep{Griffin} proved that $\widetilde A_n(V)$ acts on $\Omega_n(N)$ by zero modes. If $N$ is admissible, each $N(j)$ with $0\leq j\leq n$ is an $\widetilde A_n(V)$-submodule of $\Omega_n(N)$.

\begin{proposition}\label{prop:first-order-boundary}
Let $n\geq0$. The natural surjection $A_n(V)\to\widetilde A_n(V)$ has the following properties.
\begin{enumerate}
 \item If $0\leq n<7$, the surjection is an isomorphism.
 \item If $n\geq7$, there is a linear surjection from its kernel onto $V(7)$, and
 $\omega*_n\one-\omega\notin O_n(V)$.
\end{enumerate}
\end{proposition}
\begin{proof}
\emph{(1)} Let $0\leq n<7$. For $u\in V$, write $[u]=u+O_n(V)$ for its class in $V/O_n(V)$. Fix a homogeneous vector $a$, set $d=\wt(a)$, and let
\[
 f(z)=(1+z)^{d}\sum\limits_{j\geq0} [D^{(j)}a]z^j .
\]
Write $u_j=[D^{(j)}a]$. Substituting $D^{(j)}a$ into the second type of generator of $O_n(V)$ in \eqref{eq:zhu-defining-subspaces}, we obtain
\[
 (j+1)u_{j+1}=-(d+j)u_j\quad(j\ge0),
 \qquad
 \frac{d}{dz}\left((1+z)^d\sum\limits_{j\ge0}u_jz^j\right)=0 .
\]
On the other hand, $a\circ_{n,t}^{0}\one\in O_n(V)$ gives
\[
 [z^{2n+1+t}](1+z)^nf(z)=0\quad(t\ge0).
\]
Thus $P(z)=(1+z)^nf(z)$ is a polynomial in $z$ of degree at most $2n$, with coefficients in $V/O_n(V)$.
Choose a basis of the finite-dimensional space spanned by the coefficients of this polynomial and consider each coordinate separately.
Since $f(z)=P(z)/(1+z)^n$, each coordinate has at most a pole of order $n$ at $z=-1$ and no other finite poles. If such a pole has order $b$, the leading term of the coordinate is $c(1+z)^{-b}$ with $c\ne0$. Its derivative has leading term $-bc(1+z)^{-b-1}$, which is nonzero because $1\le b\le n<7$. This contradicts $f'(z)=0$.
Thus $f(z)$ is a polynomial of degree at most $n$. Since $f'(z)=0$ and $n<7$,
\[
 f(z)=f(0)=[a],
 \qquad [D^{(j)}a]=\binom{-d}{j}[a]\quad(j\ge0).
\]
It follows that the identity map induces $A_n(V)\cong\widetilde A_n(V)$.

\emph{(2)} Let $n\geq7$. For homogeneous $a$ of weight $d$, set $\lambda(a)=a_{d-8}\one$ and extend $\lambda$ linearly. By the creation property, $\lambda(a)=D^{(7-d)}a\in V(7)$ if $d\leq7$, and $\lambda(a)=0$ if $d>7$. The identity $Y(D^{(1)}a,z)=\partial_z Y(a,z)$ gives $\lambda(D^{(1)}a+d a)=7\lambda(a)=0$. To evaluate $\lambda$ on $a\circ_{n,t}^s b$, take $b$ homogeneous and expand the numerator. The $i$th term has weight $d+\wt(b)+2n+1+t-i$. Since $i\leq d+n+s$, its weight is at least $n+1$, so the term lies in the kernel of $\lambda$. Thus $\lambda$ factors through $A_n(V)$.

If $a\in V(7)$, then $D^{(7)}a+a\in\widetilde O_n(V)$ since $\binom{-7}{7}=-1$ in $k$. Also, $\lambda(D^{(7)}a+a)=a$. Thus $\lambda$ maps the kernel of the natural surjection onto $V(7)$. This space is nonzero: $\lambda(\omega)=L(-7)\one$ and $L(5)L(-7)\one=5\omega\ne0$.

If $d>7$, every term of $a*_n\one$ has weight at least $d$, so $\lambda(a*_n\one)=0$.
For $d\leq7$, the composition formula for divided powers gives $\lambda(D^{(r)}a)=\binom{7-d}{r}\lambda(a)$. Substituting in \eqref{eq:zhu-multiplication} gives
\begin{align*}
 \lambda(a*_n\one)
 &=\sum\limits_{j=0}^n(-1)^j\binom{n+j}{n}
     [z^{n+j}](1+z)^{d+n}(1+z)^{7-d}\,\lambda(a)\\
 &=\sum\limits_{j=0}^n(-1)^j\binom{n+j}{n}\binom{n+7}{n+j}\lambda(a)\\
 &=\binom{n+7}{n}\sum\limits_{j=0}^7(-1)^j\binom{7}{j}\lambda(a)=0.
\end{align*}
The last sum includes every index from $0$ to $7$ since $n\ge7$.
Thus $\lambda(\omega*_n\one-\omega)=-L(-7)\one\ne0$ for every $n\ge7$.
\end{proof}

\begin{remark}
Ren \citep{Ren} writes $s,t\in\mathbb Z$ and $s\le t$ in the definition, and takes $0\le s\le t$ in the proof.
If negative parameters are allowed, taking $s=t=-2n-1$ gives
\[
 \one\circ_{n,-2n-1}^{-2n-1}b
 =\Res_z z^{-1}(1+z)^{-n-1}Y(\one,z)b=b.
\]
Thus the quotient is zero if these negative parameters are allowed. We use the nonnegative parameters in the proof to define $A_n(V)$ and the product $*_n$.

Ren \citep{Ren} uses skew-symmetry and the argument of Dong, Li and Mason \citep{DLM} in characteristic zero to obtain the first formula in his Lemma 3.1. When the second vector is the vacuum,
the right-hand side becomes
\[
 \sum\limits_{m=0}^n(-1)^n\binom{n+m}{n}
       \Res_z z^{-n-m-1}(1+z)^{m-1}a
 =(-1)^n[z^n](1+z)^{-1}a=a .
\]
For $m\ge1$, the polynomial $(1+z)^{m-1}$ has degree less than $n+m$, so only the term $m=0$ contributes.
Thus the formula with the vacuum gives $[a*_n\one]=[a]$. At $n=7$, Proposition~\ref{prop:first-order-boundary} gives a counterexample to this identity.

The difference arises at the seventh divided power. On substituting the vacuum, the congruence used by Dong, Li and Mason \citep{DLM} in their skew-symmetry argument gives
$[Y(u,z)\one]=(1+z)^{-\wt(u)}[u]$, whose $j$th coefficient is $\binom{-\wt(u)}{j}[u]$.
The second type of generator of $O_n(V)$ in \eqref{eq:zhu-defining-subspaces} gives
\[
 j[D^{(j)}u]=-(\wt(u)+j-1)[D^{(j-1)}u]\qquad(j\ge1).
\]
In characteristic $7$, the coefficient of $[D^{(7)}u]$ is zero at $j=7$. Taking $u=\omega$ in $A_7(V)$,
we use the first six steps of the recurrence and the map $\lambda$ in the proof of Proposition~\ref{prop:first-order-boundary} to obtain
\[
 [z^7](1+z)^2[Y(\omega,z)\one]
   =[D^{(7)}\omega+\omega]\ne0,
 \qquad \lambda(D^{(7)}\omega+\omega)=L(-7)\one .
\]
In $\widetilde A_n(V)$, the corresponding relation makes the seventh coefficient zero.
\end{remark}

We expand in the formal variable $u$ about $u=1$. Write $E(t)=\sum\limits_{r\geq0}D^{(r)}t^r$ and set $F(u)=E(u-1)u^{L(0)}$, where $u^{L(0)}$ acts on a vector of weight $d$ by $u^d$.

\begin{corollary}\label{cor:first-order-summands}
Let $q=\lfloor n/7\rfloor$. The series $F(u)$ induces an action on $A_n(V)$. For $-q\le j\le q$, let $A_n(V)^{(j)}$ consist of the elements on which $F(u)$ acts as multiplication by $u^{7j}$. Then
\[
 A_n(V)=\bigoplus\limits_{j=-q}^q A_n(V)^{(j)} .
\]
The summand with index $0$ is naturally isomorphic to $\widetilde A_n(V)$, and $a\mapsto a*_n\one$ induces the projection onto this summand in $A_n(V)$.
\end{corollary}
\begin{proof}
The compatibility of translation and the integer grading gives $F(u)F(v)=F(uv)$. Taking the coefficient of $v-1$ shows that $F(u)$ commutes with $D^{(1)}+L(0)$.

For homogeneous $a$ and arbitrary $b$, set $N=2n+2+t$. Apply $F(u)$ to $a\circ_{n,t}^{s}b$. In the resulting residue, first scale the variable by $u$ and then translate it by $u-1$. This gives
\[
 F(u)(a\circ_{n,t}^{s}b)
  =u^{N-1-n-s}\sum\limits_{i\geq0}
     \binom{N+i-1}{i}(u-1)^i\bigl(a\circ_{n,t+i}^{s}F(u)b\bigr).
\]
Expand the denominator $(z-(u-1))^{-N}$ about $u=1$. Since $s\leq t+i$, the expansion shows that $F(u)$ is well defined on $A_n(V)$. For homogeneous $a$, we have $F(u)[a]=f(u-1)$ with $f$ as above. Since $a\circ_{n,t}^{0}\one\in O_n(V)$, we can write
\[
 u^n f(u-1)=\sum\limits_{\ell=0}^{2n}p_\ell u^\ell .
\]
The identity $f'=0$ from Proposition~\ref{prop:first-order-boundary} gives $(\ell-n)p_\ell=0$ for every $\ell$. Thus only powers $u^{7j}$ with $-q\leq j\leq q$ occur in $f(u-1)$.
For $x\in A_n(V)$, write $F(v)x=\sum_{j=-q}^q v^{7j}x_j$. Then
\[
 \sum\limits_{j=-q}^q v^{7j}F(u)x_j
 =F(u)F(v)x=F(uv)x
 =\sum\limits_{j=-q}^q v^{7j}u^{7j}x_j .
\]
Comparing the coefficients of $v^{7j}$ gives $F(u)x_j=u^{7j}x_j$, and setting $v=1$ gives $x=\sum_{j=-q}^q x_j$. If a sum of vectors from these summands is zero, the same coefficient comparison after applying $F(v)$ shows that each vector is zero.

The quotient $\widetilde A_n(V)$ is obtained by imposing $F(u)[a]=[a]$ for every $a\in V$. Thus it is the summand with index $0$. In the residue for $a*_n\one$, the component of $f(z)$ corresponding to $(1+z)^{7j}$ has coefficient
\[
 \sum\limits_{m=0}^n(-1)^m\binom{n+m}{n}\binom{n+7j}{n+m}.
\]
For $j<0$ each term is zero. For $j>0$, we have $7j\leq n$, so the sum is $\binom{n+7j}{n}(1-1)^{7j}=0$. For $j=0$ it is $1$. Thus $[a*_n\one]$ is the component of $[a]$ with index $0$, so the map depends only on $[a]$.
\end{proof}

\begin{proposition}\label{prop:first-order-product}
The operation $*_n$ induces an associative product on $A_n(V)$. In the decomposition of Corollary~\ref{cor:first-order-summands}, set $K_n=\bigoplus\limits_{j\ne0}A_n(V)^{(j)}$. Then the summand with index $0$ is a subalgebra isomorphic to $\widetilde A_n(V)$, $K_n$ is a left module for this subalgebra, and
\[
 (a,x)(b,y)=(ab,ay)
 \qquad\bigl(a,b\in\widetilde A_n(V),\ x,y\in K_n\bigr).
\]
Consequently $K_n A_n(V)=0$. The class of the vacuum is a left identity of $A_n(V)$. If $n\geq7$, then $A_n(V)$ has no right identity.
\end{proposition}
\begin{proof}
Let $C_n$ be the subspace spanned by the vectors in \eqref{eq:zhu-circle-op}. For homogeneous $a$, let
\[
 P_N(a)b=\Res_z(1+z)^{\wt(a)+n}z^{-N}Y(a,z)b.
\]
Then $C_n$ is spanned by $P_N(a)b$ with $N\geq2n+2$, whereas $a*_n b$ involves only $P_{n+m+1}(a)b$ with $0\leq m\leq n$.

First we show that $V*_n C_n\subseteq C_n$. Let $M\geq n+1$ and $N\geq2n+2$. The commutator formula for modes expresses the commutator of $P_M(a)$ and $P_N(b)$ as a sum of residues of the form
\[
 \Res_z \partial_z^{(i)}
  \bigl((1+z)^{\wt(a)+n}z^{-M}\bigr)
  (1+z)^{\wt(b)+n}z^{-N}Y(a_i b,z).
\]
If $l$ of the $i$ derivatives act on $(1+z)^{\wt(a)+n}$, the resulting term is a scalar multiple of $(a_i b)\circ_{n,t}^{s}c$, with
$s=n+i+1-l$ and $t=M+N+i-l-2n-2$, so $0\leq s\leq t$. In the product in the reverse order, $P_N(b)$ acts last. Thus all terms lie in $C_n$.

To compute $P_M(P_N(a)b)c$, write $d=\wt(a)$ and $d'=\wt(b)$. In the expansion of $P_N(a)b$, the term $\binom{d+n}{i}a_{i-N}b$ has weight $d+d'+N-1-i$. Thus the binomial theorem gives
\[
 P_M(P_N(a)b)c
 =\Res_x\Res_z
 \frac{(1+x)^{d'+N-1}(1+x+z)^{d+n}}{x^M z^N}
 Y(Y(a,z)b,x)c .
\]
With $y=x+z$, the iterate formula expresses this as the difference of the residues of two ordered products of vertex operators with common factor
\[
 (1+y)^{\wt(a)+n}(1+x)^{\wt(b)+N-1}
              x^{-M}(y-x)^{-N}.
\]
In the term with $Y(a,y)Y(b,x)c$, expand $(y-x)^{-N}$ in powers of $x/y$. In each resulting term, $P_{N+i}(a)$ acts last, with $i\geq0$. In the term with $Y(b,x)Y(a,y)c$, expand in powers of $y/x$. The last operation is $\circ_{n,t}^{s}$ with $s=N-1-n$ and $t=M+N+i-2n-2$. For $N\geq n+1$ these satisfy $0\leq s\leq t$. If $N\geq2n+2$, both terms lie in $C_n$, and therefore $C_n*_n V\subseteq C_n$.

The same calculation proves associativity modulo $C_n$. Set $N=n+m+1$ and sum as in \eqref{eq:zhu-multiplication}. All products in the reverse order lie in $C_n$. For the products in the original order, put $j=m+i$. If $j>n$, then $P_{n+j+1}(a)$ acts last, so the term also lies in $C_n$. For $j\leq n$, the coefficients combine as follows:
\[
 \sum\limits_{m=0}^j(-1)^m\binom{n+m}{n}\binom{n+j}{j-m}
       (1+x)^m x^{j-m}
 =(-1)^j\binom{n+j}{n}.
\]
Thus the remaining iterated residues give $a*_n(b*_n c)$.

It remains to check that the product descends through the generator $D^{(1)}a+\wt(a)a$ of $O_n(V)$. Let $F(u)$ be as in Corollary~\ref{cor:first-order-summands}. Making the same change of variable in \eqref{eq:zhu-multiplication} gives the following congruences modulo $C_n$:
\[
 (F(u)a)*_n b\equiv a*_n b,\qquad
 F(u)(a*_n b)\equiv a*_n F(u)b .
\]
For the term with index $m$ in \eqref{eq:zhu-multiplication}, set $N=n+m+1$. In the first congruence, apply
$Y(D^{(r)}a,z)=\partial_z^{(r)}Y(a,z)$. On summing over $r$,
the factor $(1+z)^r$ in $(1+z)^{\wt(a)+n+r}$ changes the variable of the Taylor expansion to
$(u-1)(1+z)$. For the second congruence, use
$F(u)Y(a,z)b=u^{\wt(a)}Y(a,uz+u-1)F(u)b$.
Both congruences thus involve residues of the form
\[
 u^{\wt(a)}\Res_z (1+z)^{\wt(a)+n}z^{-N}Y(a,uz+u-1)c
\]
with $c=b$ in the first and $c=F(u)b$ in the second.
Under the substitution $x=uz+u-1$, the numerator, denominator and change of variable in the residue give the factor $u^m$.
Expanding $(x-u+1)^{-N}$ about $u=1$ gives
\[
 u^m\sum\limits_{i\ge0}\binom{N+i-1}{i}(u-1)^i P_{N+i}(a)c .
\]
For $j=m+i>n$, we have $N+i=n+j+1\ge2n+2$, so the term belongs to $C_n$.
For $0\le j\le n$, the total coefficient of $P_{n+j+1}(a)c$ is
\[
 \sum\limits_{m=0}^j(-1)^m\binom{n+m}{n}
   \binom{n+j}{j-m}u^m(u-1)^{j-m}
 =\binom{n+j}{n}\bigl((u-1)-u\bigr)^j.
\]
For $j=0$ the coefficient is $1$. If $n\ge1$, the coefficient for $j=1$ is
$(n+1)(u-1)-(n+1)u=-(n+1)$. Thus the remaining coefficients are those of \eqref{eq:zhu-multiplication}.
Taking the coefficient of $u-1$ in the first congruence gives $((D^{(1)}+L(0))a)*_n b\in C_n$, and in the second gives $a*_n((D^{(1)}+L(0))b)\in O_n(V)$. The associative product therefore descends to $A_n(V)$.

The first congruence shows that only the summand with index $0$ of the left factor contributes to the product. By the second, left multiplication preserves each summand of the right factor. On the summand with index $0$, the natural surjection identifies the product with that of $\widetilde A_n(V)$. This proves the formula. By \eqref{eq:zhu-multiplication}, $\one*_na=a$, so the class of the vacuum is a left identity.
If $e$ is a right identity, then $e=[\one]*_ne=[\one]$.
For $n\geq7$, Proposition~\ref{prop:first-order-boundary} shows that $[\omega*_n\one]\ne[\omega]$, so no right identity exists.
\end{proof}

\section{Rationality and determination of the higher Zhu algebras}

\subsection{Generators and relations of the Zhu algebra}\label{sec:zhu}

Write $Y(\omega,z)=\sum\limits_{m\in\mathbb Z} L(m)z^{-m-2}$. Let $u\in V$ be homogeneous of weight $d$, and set $x=[\omega]\in A(V)=V/O(V)$. Since $L(-1)u+du\in O(V)$, we have $[L(-1)u]=-d[u]$. It follows that
\[
 x[u]=[\omega*_0u]=[L(-2)u+2L(-1)u+du]=[L(-2)u]-d[u] ,
\]
and hence $[L(-2)u]=(x+d)[u]$. The relation $\omega\circ_{0,t}^{0}u\in O(V)$ gives
\[
 [L(-t-3)u]+2[L(-t-2)u]+[L(-t-1)u]=0\qquad(t\geq0).
\]
With the two initial values above, this recurrence yields
\begin{equation}\label{eq:ward}
 [L(-m)u]=(-1)^m((m-1)x+d)[u]\qquad(m\geq1).
\end{equation}
The vacuum module is spanned by finite products of the $L(-m)$ applied to $\one$. Repeated application of \eqref{eq:ward} expresses the class of each such vector as a polynomial in $x$.

Dong and Ren \citep{DR} showed that the weight-$4$ vector $q=(L(-2)^2-2L(-4))\one$ is a singular vector of the Virasoro vacuum module in characteristic $7$. Its image in the simple graded quotient $V$ is therefore zero. By \eqref{eq:ward},
\begin{equation}\label{eq:quad}
 0=[q]=(x^2+2x)-2(3x)=x(x-4).
\end{equation}
The vacuum top level gives a one-dimensional representation with $x$ acting as $0$. To determine $A(V)$, it remains to construct a graded $V$-module with a one-dimensional top level on which $x$ acts as $4$.

\subsection{Clifford modes and cyclic modules}\label{sec:fold}

\subsubsection{Clifford modes in residue classes}

Following Dong and Ren \citep{DR}, let $\mathcal F$ be the vacuum module for the Clifford algebra with generators $\psi_r$, where $r\in\mathbb Z+\tfrac12$, and defining relations
\[
 \psi_r\psi_s+\psi_s\psi_r=\delta_{r+s,0}.
\]
The generator $\psi_r$ acts on $\mathcal F$ as the $r$th Clifford mode. The positive modes ($r>0$) annihilate the vacuum vector $\one$, and the negative modes ($r<0$) generate $\mathcal F$ from it. As an exterior algebra, $\mathcal F$ has a basis consisting of the vacuum and the vectors
\[
 e_{a_1}\cdots e_{a_\ell}
 =\psi_{-a_1-\frac12}\cdots\psi_{-a_\ell-\frac12}\one,
 \qquad a_1>\cdots>a_\ell\geq0,
\]
where $e_a=\psi_{-a-\frac12}\one$. The weight of $e_{a_1}\cdots e_{a_\ell}$ is $\sum\limits_{j=1}^{\ell}(a_j+\tfrac12)$.

Set
\[
 \psi(z)=\sum\limits_{r\in\mathbb Z+\frac12}\psi_r z^{-r-\frac12}.
\]
By the Clifford relations, the singular part of $\psi(z)\psi(w)$ is $(z-w)^{-1}$. In a normally ordered product we move the negative modes to the left of the positive modes, inserting a minus sign each time two odd modes are interchanged. We use the same order of modes for Hasse derivatives. The Virasoro element of this vertex operator superalgebra has central charge $\frac12$, and the Virasoro modes satisfy
\begin{equation}\label{eq:virfer}
 [L(-m),e_a]=\bigl(a+\tfrac{m+1}{2}\bigr)e_{a+m},\qquad
 L(-m)\one=\frac12\sum\limits_{\substack{a>b\geq0\\ a+b=m-1}}(a-b)e_ae_b
 \quad(m>0).
\end{equation}
In the commutator, $e_a$ stands for the negative Clifford mode $\psi_{-a-\frac12}$ acting on $\mathcal F$. Both identities follow from the Clifford relations and the formula for the Virasoro element.

For a negative Clifford mode indexed by $-a-\frac12$, write $a=7q+i$ with $0\leq i\leq6$. Let $E$ be the $7$-dimensional $k$-space with basis $e_0,\ldots,e_6$, where $e_i$ corresponds to the residue $i$. For a formal variable $w$, set
\[
 \chi_i(w)=\sum\limits_{q\in\mathbb Z}\psi_{-7q-i-\frac12}w^q
 =\sum\limits_{r\in\mathbb Z+\frac12}\chi_i(r)w^{-r-\frac12},
 \qquad \chi_i(r)=\psi_{7r+3-i}.
\]
Equip $E$ with the bilinear form $\langle e_i,e_j\rangle_E=\delta_{i+j,6}$. Indeed, if $a=7q+i$ and $b=7q'+j$, the condition $a+b=-1$ for a contraction of the original Clifford modes holds precisely when $i+j=6$ and $q+q'=-1$. In the new grading, the exterior generator $e_{7q+i}$ has weight $q+\frac12$.

Write $\bigwedge^3 E$ for the third exterior power, spanned by exterior products of three vectors of $E$. To express the commutators of Virasoro modes with Clifford modes, define the following matrices on $E$, where $d$ is the shift in the residue index:
\begin{equation}\label{eq:block-vir-matrix}
 X_de_i=\bigl(i+\tfrac{1+d}{2}\bigr)e_{i+d}
 \qquad(-5\leq d\leq5),
\end{equation}
The right-hand side is zero when $i+d$ lies outside $0,\ldots,6$. Write $e_ie_je_\ell=e_i\wedge e_j\wedge e_\ell$, and let matrices act as derivations on exterior products.

We first find a vector in the common kernel of $X_0$ and $X_1$.
On $e_ie_je_\ell$, the eigenvalue of $X_0$ is $i+j+\ell+\frac32$. For $0\leq i<j<\ell\leq6$ it vanishes in $k$ precisely when $i+j+\ell=9$. Thus the kernel of $X_0$ has basis
\[
 e_0e_3e_6,\quad e_0e_4e_5,\quad e_1e_2e_6,\quad
 e_1e_3e_5,\quad e_2e_3e_4 .
\]
Let $c_1,\ldots,c_5$ be the coordinates in this basis, in the indicated order. Applying $X_1e_i=(i+1)e_{i+1}$ to the factors and comparing coefficients gives
\[
 4c_1+6c_2=0,\quad c_2+4c_4=0,\quad
 c_1+3c_3+6c_4=0,\quad 2c_4+5c_5=0 .
\]
The solution space is one-dimensional over $k$. Setting $c_4=2$ gives the generator
\[
 \Phi=5e_0e_3e_6+6e_0e_4e_5+6e_1e_2e_6+2e_1e_3e_5+2e_2e_3e_4 .
\]
Let $\mathfrak g=\{X\in\mathfrak{so}(E):X\Phi=0\}$ be the Lie algebra of the stabilizer of $\Phi$ in the orthogonal group.

\begin{lemma}\label{lem:clifford-stabilizer}
The matrices $X_d$ belong to $\mathfrak g$, and $\dim_k\mathfrak g=14$.
\end{lemma}
\begin{proof}
We choose an integral lift of $\Phi$ to compute the stabilizer equations over the integers. To make the symmetric bilinear form defined by the lift proportional to the dual form on $E$, set $E_{\mathbb Z}=\bigoplus_{i=0}^{6}\mathbb Ze_i$. Take $\Psi$ in its third exterior power with integer coefficients $c_1,\ldots,c_5$ on the five exterior products appearing in $\Phi$, in the same order. Let $\{e^i\}$ be the dual basis to $\{e_i\}$. Consider
\[
 (\iota_{e^i}\Psi)\wedge(\iota_{e^j}\Psi)\wedge\Psi ,
\]
where $\iota_{e^i}$ denotes contraction by $e^i$. The coefficient of $e_0\wedge\cdots\wedge e_6$ defines a symmetric bilinear form on the dual space. Each exterior product in $\Psi$ has index sum $9$. The index sum in the displayed product is therefore $27-i-j$, and a nonzero term has index sum $21$. Thus only the entries with $i+j=6$ can be nonzero. For $(i,j)=(0,6),(1,5),(2,4),(3,3)$, the respective coefficients are
\[
 3c_1c_2c_3,\qquad -3c_2c_3c_4,\qquad
 -3c_2c_3c_5,\qquad 6c_1c_4c_5 .
\]
For example, the coefficient at $(0,6)$ is obtained by substituting $\iota_{e^0}\Psi=c_1e_3e_6+c_2e_4e_5$ and $\iota_{e^6}\Psi=c_1e_0e_3+c_3e_1e_2$ into the exterior product above. Requiring the four entries to be equal and nonzero makes this form a nonzero multiple of the dual form. The resulting equations give $c_4=c_5=-c_1$ and $c_2c_3=2c_1^2$. We take $c_4=c_5=2$ and choose $c_2=-1$ to lift the second coefficient $6$ of $\Phi$. This yields
\[
 (c_1,c_2,c_3,c_4,c_5)=(-2,-1,-8,2,2).
\]
Modulo $7$, the resulting coefficients agree with those of $\Phi$. The matrix of the form is $-48(\delta_{i+j,6})_{0\leq i,j\leq6}$, which is nondegenerate modulo $7$.

Let $E_{ij}$ send $e_j$ to $e_i$ and all other basis vectors to zero. For $0\leq a<b\leq6$, the matrices
$B_{ab}=E_{a,6-b}-E_{b,6-a}$ form a basis of $\mathfrak{so}(E)$, with $B_{ab}$ of shift $d=a+b-6$. In each row of the table, $x_1,x_2,\ldots$ are the coordinates in the listed order of the pairs $(a,b)$, and $e_{ijl}$ denotes $e_i\wedge e_j\wedge e_l$. The action of the corresponding linear combination of matrices on $\Psi$ is the product of the linear expression in the third column and the vector in the fourth column.
\[
\begin{array}{r|l|l|l}
 d & (a,b) & \text{Linear expression} & \text{Exterior vector}\\ \hline
 -3 &(0,3),(1,2)&2x_1+x_2&-e_{015}-e_{024}+4e_{123}\\
 -2 &(0,4),(1,3)&4x_1-x_2&2e_{016}+e_{034}+2e_{124}\\
 -1 &(0,5),(1,4),(2,3)&4x_1+x_3&-2e_{026}+e_{035}+2e_{125}\\
 0 &(0,6),(1,5),(2,4)&-x_1+x_2+x_3&e_{045}-8e_{126}\\
 1 &(1,6),(2,5),(3,4)&x_1+2x_3&e_{046}-4e_{136}-e_{145}\\
 2 &(2,6),(3,5)&-x_1+2x_2&e_{056}+4e_{236}+e_{245}\\
 3 &(3,6),(4,5)&x_1+4x_2&2e_{156}+2e_{246}-e_{345}
\end{array}
\]
For instance, $B_{03}$ replaces $e_3$ by $e_0$ and $e_6$ by $-e_3$ in the individual exterior factors. This gives $-2e_{015}-2e_{024}+8e_{123}$. The four basis matrices of shifts $\pm4,\pm5$ annihilate $\Psi$ by the same calculation. The seven exterior vectors in the table have distinct index sums $9+d$ and remain linearly independent after reduction. Thus the seven equations obtained by setting the entries of the third column to zero define the stabilizer, and $\dim\mathfrak g=21-7=14$.

In \eqref{eq:block-vir-matrix}, the entries on the shift diagonal paired by reflection in the line $i+j=6$ sum to $7$, so $X_d$ belongs to $\mathfrak{so}(E)$ over $k$. For a given shift $d$, the $B_{ab}$ coordinate of $X_d$ is the entry at $E_{a,6-b}$, that is, the coefficient of $e_a$ in $X_de_{6-b}$, namely $6-b+\frac{1+d}{2}=\frac{13-2b+d}{2}$. Substituting twice these coordinates into the third column gives the seven integers $14,7,14,7,14,7,28$. They vanish in $k$, where $2$ is invertible. Hence every $X_d$ annihilates $\Phi$.
This proves the assertion about the common kernel as well.
\end{proof}

Define $A,B$ by their entries immediately below the diagonal and $F,G$ by their entries immediately above the diagonal:
\[
\begin{aligned}
 A &: (1,0,3,-3,0,-1), & B &: (0,2,0,0,-2,0),\\
 F &: (1,0,\frac23,-\frac23,0,-1), & G &: (0,\frac12,0,0,-\frac12,0).
\end{aligned}
\]
All other entries are zero. Comparing the entries with \eqref{eq:block-vir-matrix} gives $X_1=A+B$ and $X_{-1}=F+4G$ over $k$.

For $X\in\mathfrak g$, write $X_{ji}$ for the entries of its matrix in the basis $e_0,\ldots,e_6$ of $E$. On the Clifford vacuum module in the new grading, define
\[
 J_X(w)=\frac12\sum\limits_{i,j=0}^{6} X_{ji}:\chi_j(w)\chi_{6-i}(w):
       =\sum\limits_{n\in\mathbb Z} J_X(n)w^{-n-1},
\]
Here the colons denote normal ordering, and $e_{6-i}$ is dual to $e_i$ with respect to the form on $E$.
Let $(X,Y)_{\mathfrak g}=\tfrac12\operatorname{tr}_E(XY)$ be the invariant form used to define
the affine Lie algebra $\widehat{\mathfrak g}=\mathfrak g[t,t^{-1}]\oplus k\mathbf k$,
where $\mathbf k$ is central.

\begin{proposition}\label{prop:clifford-affine}
The Lie algebra $\mathfrak g$ is isomorphic to the split Lie algebra of type $G_2$. The matrices $A,F$ correspond to the short simple root and its negative, respectively, and
$B,G$ correspond to the long simple root and its negative, respectively. The assignments $X\otimes t^n\mapsto J_X(n)$ and
$\mathbf k\mapsto \operatorname{Id}_{\mathcal F}$ define a level-one representation of $\widehat{\mathfrak g}$ on
$\mathcal F$.
\end{proposition}
\begin{proof}
The rows for $d=\pm1$ show that all four matrices lie in $\mathfrak g$. Set $H=[A,F]$ and $K=[B,G]$. Let $P,Q$ have shifts $d,e$ and write $Pe_i=p_ie_{i+d}$ and $Qe_i=q_ie_{i+e}$. Then
\begin{equation}\label{eq:shift-bracket}
 [P,Q]e_i=(q_ip_{i+e}-p_iq_{i+d})e_{i+d+e},
\end{equation}
where coefficients outside the allowed range are set to zero. For $P=A,Q=B$, the coefficient in column zero is $-2$. The same formula gives $[A,G]=[B,F]=0$, and the diagonals of $H,K$ are, respectively,
\[
 (-1,1,-2,0,2,-1,1),\qquad (0,-1,1,0,-1,1,0).
\]
Taking the commutator of a diagonal matrix with a matrix of shift $d$ multiplies the entry in column $i$ by the difference of the diagonal entries at $i+d$ and $i$. Let $\alpha,\beta$ be the short and long simple roots corresponding to $A,B$, respectively. The adjoint action gives the Cartan matrix
\[
 \begin{pmatrix}2&-3\\-1&2\end{pmatrix},
\]
whose rows are indexed by the simple coroots and whose columns are indexed by the simple roots. The eigenvalues on $F,G$ have the opposite signs to those on $A,B$, respectively.

Write $C_j^+=(\operatorname{ad}A)^jB$ and $C_j^-=(\operatorname{ad}F)^jG$ for $1\leq j\leq3$, and set $C_4^+=[B,C_3^+]$ and $C_4^-=[G,C_3^-]$. Formula \eqref{eq:shift-bracket} gives the coefficients for shifts $d,-d$ in the last two columns below, in increasing order of the allowed column indices.
\[
\begin{array}{c|r|l|l}
 j&d&C_j^+&C_j^-\\\hline
 1&2&(-2,6,0,-6,2)&(\frac12,-\frac13,0,\frac13,-\frac12)\\
 2&3&(-12,-18,18,12)&(-\frac23,-\frac29,\frac29,\frac23)\\
 3&4&(54,0,-54)&(-\frac23,0,\frac23)\\
 4&5&(-108,108)&(-\frac13,\frac13)
\end{array}
\]
In terms of the simple roots $\alpha,\beta$, the positive roots and their corresponding matrices are
\[
 \begin{array}{c|ccc}
 \text{Short root}&\alpha&\alpha+\beta&2\alpha+\beta\\
 \text{Matrix}&A&C_1^+&C_2^+\\ \hline
 \text{Long root}&\beta&3\alpha+\beta&3\alpha+2\beta\\
 \text{Matrix}&B&C_3^+&C_4^+
 \end{array}
\]
Formula \eqref{eq:shift-bracket} also gives $[A,C_3^+]=[B,C_1^+]=[F,C_3^-]=[G,C_1^-]=0$, which are the two sets of Serre relations. All these commutator identities hold over the rational numbers. By the Chevalley--Serre presentation \citep{Serre}, sending the simple root generators to $A,B,F,G$ defines a homomorphism from the split Lie algebra of type $G_2$ to $\mathfrak{so}(E_{\mathbb Q})$, where $E_{\mathbb Q}=E_{\mathbb Z}\otimes_{\mathbb Z}\mathbb Q$ has the same form.
Along the short simple root string the Chevalley root vectors have images $\frac{1}{j!}C_j^\pm$ for $1\leq j\leq3$, up to sign. Since $3\alpha$ is not a root, the bracket of the root vectors for $\beta$ and $3\alpha+\beta$ has structure constant $\pm1$. Thus the root vectors for the highest root and its negative have images $\frac{1}{3!}C_4^\pm$, up to sign. All denominators are invertible in $\mathbb Z_{(7)}$, so the homomorphism restricts to the Chevalley form over $\mathbb Z_{(7)}$. After reduction to $k$, the eight matrices $C_1^\pm,\ldots,C_4^\pm$ are nonzero. At shift $1$, the coefficient lists for $A,B$ are linearly independent, as are those for $F,G$ at shift $-1$. Including the diagonal matrices $H,K$ gives $14$ linearly independent matrices, so the reduced homomorphism maps isomorphically onto the stabilizer $\mathfrak g$.

The Clifford relations and the skew-symmetry of $X$ with respect to the form on $E$ yield
\[
 [J_X(n),\chi_i(r)]=\sum\limits_{j=0}^{6} X_{ji}\chi_j(n+r).
\]
For $X,Y\in\mathfrak g$, the single contractions give the term for $[X,Y]$, and the double contraction gives the central term. The mode bracket is
\[
 [J_X(m),J_Y(n)]
 =J_{[X,Y]}(m+n)+m\delta_{m+n,0}\,\tfrac12\operatorname{tr}_E(XY)\operatorname{Id}_{\mathcal F}.
\]
Since $\operatorname{tr}_E(BG)=2$, the form takes the value $1$ on the Chevalley generators for the long simple root and its negative. The assignments $X\otimes t^m\mapsto J_X(m)$ and $\mathbf k\mapsto\operatorname{Id}_{\mathcal F}$ therefore give a level-one representation.
\end{proof}

Lemma~\ref{lem:clifford-stabilizer} will allow us to express the Virasoro modes in terms of affine modes in the new grading.
We then use Proposition~\ref{prop:clifford-affine} to compare the cyclic modules generated by the two actions.

\subsubsection{Cyclic modules and the correspondence between vertex operators}\label{sec:clifford-cycles}

On each block, set $g(z)e_i=\sum\limits_{j=i}^{6}\binom ji z^{j-i}e_j$ and extend $g(z)$ to the exterior algebra.
Let $Y_{\mathrm{o}}$ and $Y_{\mathrm{b}}$ denote the vertex operators in the original and the new presentations, respectively.

\begin{lemma}\label{lem:clifford-fold-fields}
The matrix $g(z)$ preserves the form on $E$, fixes $\Phi$, and has inverse $g(-z)$. For any $a\in\mathcal F$,
\begin{equation}\label{eq:fold}
 Y_{\mathrm{o}}(a,z)=Y_{\mathrm{b}}(g(z)a,z^7).
\end{equation}
\end{lemma}
\begin{proof}
The bilinear form is preserved by the identity
\[
 \langle g(z)e_i,g(z)e_{i'}\rangle_E
 =z^{6-i-i'}\binom7{i+i'+1}=\delta_{i+i',6}
 \qquad(i+i'\leq6).
\]
For $i+i'>6$ the pairing is zero. On $E$, we have
$g(z)=\sum_{r=0}^6 z^r X_1^r/r!$, and $X_1^7=0$, so $g(-z)$ is its inverse.
The index sum in each term of $\Phi$ is $9$ and can increase at most to $15$. Hence the coefficients of $g(z)\Phi$ are those of the exponential of the derivation induced by $X_1$ through degree $6$, since $r!$ is invertible in $k$ for $0\leq r\leq6$. By Lemma~\ref{lem:clifford-stabilizer}, $X_1\Phi=0$, so $g(z)\Phi=\Phi$.

For every integer $q$, comparing coefficients in
$(1+t)^{7q+j}=(1+t^7)^q(1+t)^j$ gives
\[
 \partial_z^{(7a+i)}\psi(z)
 =\sum\limits_{j=i}^6\binom ji z^{j-i}
 \bigl(\partial_w^{(a)}\chi_j\bigr)(z^7),
\]
Here $\partial^{(n)}z^m=\binom mn z^{m-n}$ is the Hasse derivative. The vertex operators of the exterior basis monomials are normally ordered products of Hasse derivatives of $\psi$ and of the $\chi_i$ in the respective presentations. In both presentations the same boundary $q\geq0$ for creation modes and $q<0$ for annihilation modes is used. Substituting the displayed identity in these products gives \eqref{eq:fold}.
\end{proof}

Let $W_{\mathrm{vac}}$ and $W_4$ be the modules generated by $\one$ and $v=e_0$, respectively, under the original Virasoro action. The subscript $4$ refers to the eigenvalue $\frac12=4$. For each integer $m$, set
\[
 B_m=\sum\limits_{\substack{-5\leq d\leq5\\7\mid m+d}}
        J_{X_d}\!\left(\frac{m+d}{7}\right).
\]

Equip the exterior algebra with the bilinear form for which the basis monomials are orthonormal. A bilinear form is contravariant if $(xu,v)=(u,x^\dagger v)$ for an anti-automorphism $\dagger$ of the acting algebra. The radical of the form consists of the vectors orthogonal to the entire space.

\begin{proposition}\label{prop:clifford-cyclic}
On $\mathcal F$, we have $L(m)=B_m$. The spaces $W_{\mathrm{vac}},W_4$ are the cyclic modules generated from $\one,e_0$ by the affine modes,
with respective affine top levels $k\one$ and $E$. Let $R_0,R_4$ be the radicals of the restrictions of this form to $W_{\mathrm{vac}},W_4$, respectively.
In each grading, these radicals are the maximal proper graded submodules of the corresponding cyclic modules.
The coefficients of $g(z)$ preserve $R_0$.
\end{proposition}
\begin{proof}
By Lemma~\ref{lem:clifford-stabilizer}, $X_d\in\mathfrak g$. Write a Clifford index as $r=-7q-i-\frac12$ with $q\in\mathbb Z$ and $0\leq i\leq6$, and write $m+r=-7(q-n)-(i+d)-\frac12$, where $0\leq i+d\leq6$ and $n=\frac{m+d}{7}$. The Clifford relations give
\[
 [L(m),\psi_r]=\bigl(-r-\tfrac m2\bigr)\psi_{m+r}.
\]
In $k$, the coefficient is $i+\frac{1+d}{2}$. For $d=\pm6$, the condition $0\le i+d\le6$ gives the sole possible coefficient $\frac72=0$ in $k$. For $-5\le d\le5$, the coefficient is the corresponding matrix entry of $X_d$ in \eqref{eq:block-vir-matrix}. The commutator formula for $J_{X_d}$ with the Clifford modes therefore gives $[B_m,\psi_r]=[L(m),\psi_r]$.

Set $\Delta_m=L(m)-B_m$. Since $\Delta_m$ commutes with all Clifford modes, we have
\[
 \psi_r\Delta_m\one=\Delta_m\psi_r\one=0\quad(r>0),
 \qquad
 \Delta_m\one\in\bigcap\limits_{r>0}\ker\psi_r=k\one .
\]
The last equality holds because the positive modes act by contraction, so their common kernel on the exterior algebra is the vacuum subspace.
In the original integer grading,
\[
 \deg J_{X_d}(n)=d-7n=-m,\qquad \deg \Delta_m=-m .
\]
Hence $\Delta_m\one=0$ for $m\ne0$. When $m=0$, the identity $L(0)\one=J_{X_0}(0)\one=0$
gives $\Delta_0\one=0$ as well. Thus on each basis monomial,
\[
 \Delta_m\psi_{r_1}\cdots\psi_{r_l}\one
 =\psi_{r_1}\cdots\psi_{r_l}\Delta_m\one=0 .
\]
It follows that $L(m)=B_m$, so $W_{\mathrm{vac}},W_4$ are contained in the respective affine cyclic modules.

By \eqref{eq:virfer}, the vectors of original Virasoro weight $6$
\[
 a_6=5e_5e_0+3e_4e_1+e_3e_2,\qquad b_6=e_4e_1
\]
are nonzero scalar multiples of $L(-6)\one$ and $L(-4)L(-2)\one$, respectively. Both vectors lie in $\bigwedge^2 E$, the second exterior power of $E$, and correspond to matrices of shift $-1$ in $\mathfrak g$. Taking the coefficient of $z^2$ in their images under $g(z)$ gives
\[
 5e_6e_1+3e_5e_2+e_4e_3,\qquad e_6e_1+3e_5e_2+3e_4e_3 ,
\]
which span the subspace of $\bigwedge^2 E$ corresponding to matrices of shift $1$ in $\mathfrak g$. For these two vertex operators the powers of $z$ from $g(z)$ range from $0$ to $6$. In \eqref{eq:fold}, the term of degree $j$ in $g(z)$ applied to either vector contributes powers $z^{j-7(m+1)}$. The exponent determines $j$ modulo $7$, and $0\le j\le6$. Once $j$ is fixed, it also determines the affine mode index $m$. The coefficients for $j=0$ therefore give all modes of the two-dimensional subspace of shift $-1$, and those for $j=2$ give all modes of the two-dimensional subspace of shift $1$. Since $a_6$ and $b_6$ are Virasoro descendants of the vacuum, the iterate formula expresses their modes in terms of Virasoro modes. In particular, their modes preserve both $W_{\mathrm{vac}}$ and $W_4$. The subspaces of shifts $1$ and $-1$ are spanned by $A,B$ and $F,G$, respectively. By Proposition~\ref{prop:clifford-affine}, their modes generate the full affine action under commutators. It follows that $W_{\mathrm{vac}},W_4$ are the respective affine cyclic modules. The affine zero modes generate $E$ from $e_0$, so $E$ is the affine top level of $W_4$.

The form for which the basis monomials are orthonormal is contravariant for both actions. Indeed, exterior multiplication and contraction are adjoint, so the adjoint of $L(m)$ is $L(-m)$ and the adjoint of $J_X(n)$ is $J_{X^{\mathsf t}}(-n)$ for $X\in\mathfrak g$. Let $R_0,R_4$ be the radicals of the restrictions of the form to the two cyclic modules. In either grading these are the maximal proper graded submodules. To see this, let a graded submodule meet the top level trivially. Pair a vector of this submodule with any vector obtained by applying negative modes to the top level. Moving the negative modes to the other side of the pairing as positive modes reduces the pairing to the top level, where it vanishes. Conversely, a submodule meeting the top level nontrivially contains the entire top level and hence equals the whole module: the lowest homogeneous subspace is one-dimensional in the original Virasoro grading, and the affine top level of the odd part is the irreducible module $E$. Thus $W_{\mathrm{vac}}/R_0$ is $V$ for the original Virasoro action and the quotient of the universal affine vacuum vertex algebra by its maximal graded ideal for the new grading. For the two actions, $W_4/R_4$ gives the respective irreducible graded cyclic quotients.

Write $g=g(z)$ and use the same notation for its action on the exterior algebra over $k[z]$. Since $g$ is orthogonal and fixes $\Phi$, it normalizes $\mathfrak g\otimes_k k[z]$. The definition of $J_X$ gives
\[
 gJ_X(n)g^{-1}=J_{gXg^{-1}}(n).
\]
Since $g\one=\one$, this identity shows that $g$ preserves $W_{\mathrm{vac}}\otimes_k k[z]$. Let $Je_i=e_{6-i}$. Then $g^{\mathsf t}=Jg^{-1}J$, and $J\Phi=-\Phi$, so $g^{\mathsf t}$ is orthogonal and fixes $\Phi$. The same argument applies to $g^{\mathsf t}$, whose action on the exterior algebra is adjoint to that of $g$ for the form with orthonormal basis monomials. For $r\in R_0$ and $w\in W_{\mathrm{vac}}$, we have $(gr,w)=(r,g^{\mathsf t}w)=0$. Comparing coefficients of $z$ now shows that every coefficient of $g(z)$ preserves $R_0$.
\end{proof}

\begin{remark}
In the proof of their Theorem 5.2, Dong and Ren \citep{DR} identify the cyclic module $W_4$ with the irreducible module of highest weight $4$. The Clifford relations give
\[
 \Phi=\bigl(2L(-4)^2L(-2)-L(-3)^3L(-1)\bigr)e_0\ne0,
 \qquad L(1)\Phi=L(2)\Phi=0.
\]
The positive Virasoro modes are generated by $L(1)$ and $L(2)$: for $m\ge3$, the relations
\[
 [L(1),L(m-1)]=(2-m)L(m),\qquad
 [L(2),L(m-2)]=(4-m)L(m)
\]
give $L(m)$ by induction, using the second relation when $m\equiv2\pmod7$. Thus $\Phi$ generates a proper graded submodule of $W_4$ with lowest relative degree $10$. In particular, $0\ne\Phi\in R_4$. Proposition~\ref{prop:weight-four-module} establishes the $V$-module structure on $W_4/R_4$, which is the irreducible module of highest weight $4$ in their classification.
\end{remark}

By \eqref{eq:fold}, it suffices to show that the vertex operators of vectors in $R_0$ in the new presentation annihilate $W_4/R_4$. We establish this in the next subsection.

\subsection{A level-one affine \texorpdfstring{$G_2$}{G2} action from two lattices}\label{sec:mixed}

\subsubsection{The root lattices and their vertex operators}

The first factor comes from the subsystem $A_2$ of long roots in $G_2$. The second has one coordinate for each pair of Clifford generators indexed by a nonzero residue class modulo $7$; see the next subsection. For $N=3,6$, let $\epsilon_i$ denote the standard basis vectors of $\mathbb Z^N$, set $\mu_N=\epsilon_1+\cdots+\epsilon_N$, and let $\pi_N$ be the orthogonal projection onto $\mu_N^\perp$. The vectors with coordinate sum zero form the root lattice $A_{N-1}=\mu_N^\perp\cap\mathbb Z^N$, which is $A_2$ for the first factor and $A_5$ for the second.

Write $\lambda_i=\pi_3(\epsilon_i)$. The short roots are $\pm\lambda_i$, and $\lambda_1+\lambda_2+\lambda_3=0$. The lattice cosets in the second factor are indexed by the sum of the coordinates before projection, taken modulo $6$. Thus, if the coset corresponding to $\lambda_i$ is indexed by $q$, addition of short roots requires $2q\equiv -q\pmod{6}$. The least positive solution $q=2$ is realized by $\nu_{rs}=\pi_6(\epsilon_r+\epsilon_s)$ ($r<s$). We therefore impose the ratio $1:2$ on the two coordinate sums and set
\[
 H=\{(a,b)\in\mathbb Z^3\oplus\mathbb Z^6:\ \textstyle\sum\limits_{i=1}^{6} b_i=2\sum\limits_{i=1}^{3}a_i\},
 \qquad L=(\pi_3\oplus\pi_6)(H).
\]
The kernel of the projection on $H$ is generated by $(\mu_3,\mu_6)$. The vectors for which both coordinate sums are zero form $A_2\oplus A_5$. Hence $L$ is generated by $A_2\oplus A_5$ and any vector $(\lambda_i,\nu_{rs})$, and $[L:A_2\oplus A_5]=3$. Let $B_2,B_5$ be the inner products on the two orthogonal factors, and set $B'=B_2+7B_5$. Suppose $\alpha,\beta\in L$ are the projections of $(a,b),(a',b')\in H$, and let $R,R'$ be the coordinate sums of $a,a'$, respectively. Then
\[
 B'(\alpha,\beta)=a\cdot a'+7b\cdot b'-5RR'\in\mathbb Z,
 \qquad B'(\alpha,\alpha)\equiv R+2R-5R^2\equiv0\pmod2.
\]
Thus $(L,B')$ is an even integral lattice. Take the product of the two cocycles
$\varepsilon_N(a,a')=(-1)^{\sum\limits_{i>j} a_i a_j'}$ on the two integral lattices. On $H$ the product has commutator $(-1)^{B'}$ and takes the value $1$ when both arguments are the central element $(\mu_3,\mu_6)$. We may therefore identify the corresponding central translation with $1$ in the twisted group algebra. For each element of $L$, choose the unique representative $(a,b)\in H$ for which the sum of the coordinates of $a$ is $-1$, $0$ or $1$. The multiplication of the resulting basis elements then determines a normalized cocycle $\varepsilon$ on $L$. Put $\eta_0=(0,\pi_6(\epsilon_4+\epsilon_5+\epsilon_6))$; then $B'(L,\eta_0)\subset\mathbb Z$. We use the same cocycle for the lattice module on the shifted space: on the component indexed by $\eta_0+\ell$, translation by $\alpha$ carries the factor $\varepsilon(\alpha,\ell)$.

McRae \citep{McRae} constructed integral forms of lattice vertex operator algebras and their coset modules. Huang and Jing \citep{HJ} described these integral forms in terms of Schur functions and related this description to the one in terms of complete symmetric functions, which we use here. For $i=2,5$, fix a $\mathbb Z$-basis of the root lattice $A_i$ and, for each basis vector $h$, define
\[
 S_{h,m}=[t^m]\exp\!\left(\sum\limits_{j\geq1}\frac{h(-j)}{j}t^j\right)
 \qquad(m\geq0).
\]
In particular, $S_{h,0}=1$. In the Heisenberg vacuum module over the rationals, $S_{h,m}$ equals $\frac1m h(-m)$ plus a polynomial in the lower modes $h(-j)$, where $j<m$ (for $m\geq1$). This triangular relation shows that the monomials in the $S_{h,m}$ ($m\geq1$) form a basis over the rationals and thus a $\mathbb Z$-basis of their $\mathbb Z$-span $\mathcal H_{i,\mathbb Z}$. Write $\mathcal H_i=k\otimes_{\mathbb Z}\mathcal H_{i,\mathbb Z}$.
For $\Lambda=L$ or $L+\eta_0$, set
\[
\begin{aligned}
 \mathcal M_{\Lambda,\mathbb Z}
 &=\bigoplus\limits_{\alpha\in\Lambda}
    (\mathcal H_{2,\mathbb Z}\otimes_{\mathbb Z}\mathcal H_{5,\mathbb Z})e^\alpha,\\
 \mathcal M_\Lambda
 &=k\otimes_{\mathbb Z}\mathcal M_{\Lambda,\mathbb Z}
   =\bigoplus\limits_{\alpha\in\Lambda}
     (\mathcal H_2\otimes_k\mathcal H_5)e^\alpha.
\end{aligned}
\]
We call the polynomial algebras $\mathcal H_2$ and $\mathcal H_5$ the Heisenberg factors of $\mathcal M_\Lambda$.
Thus products of a monomial in each factor with $e^\alpha$ form a $\mathbb Z$-basis of $\mathcal M_{\Lambda,\mathbb Z}$, and their images form a $k$-basis of $\mathcal M_\Lambda$. Each such vector lies in the summand indexed by $\alpha$. In each factor its Heisenberg degree is the sum of the degrees $m$ of the generators in the monomial. For $H\in A_5$, the Cartan zero mode $H(0)$ acts on this basis vector by the image of $(H,\alpha_5)$ in $k$, where $\alpha_5$ is the second component of $\alpha$. Indeed, this zero mode commutes with the negative Heisenberg modes and acts on $e^\alpha$ by the lattice pairing.

The vertex operators of the two factors use the formal variables $z$ and $z^7$, respectively. Write $Y'(a,z)$ for the resulting vertex operator. For $\alpha=(\alpha_2,\alpha_5)\in L$, let $e_\alpha$ denote lattice translation. On the component indexed by $\gamma$, it sends $e^\gamma$ to $e^{\gamma+\alpha}$ multiplied by the cocycle factor above. Put
\[
 E_i^\pm(\beta,t)=\exp\left(\mp\sum\limits_{m\geq1}\frac{\beta(\pm m)}m t^{\mp m}\right)
 \qquad(i=2,5),
\]
where $\beta(\pm m)$ are the modes of the corresponding Heisenberg algebra. For $\beta$ in the dual lattice $A_i^*$, write $\beta=\sum\limits_h c_hh$ in the chosen root lattice basis. Since the Gram determinants of $A_2$ and $A_5$ are $3$ and $6$, the coefficients $c_h$ lie in $\mathbb Z_{(7)}$. Over the rationals,
\[
 E_i^-(\beta,t)
 =\prod\limits_h\left(1+\sum\limits_{m\geq1}S_{h,m}t^m\right)^{c_h}.
\]
The binomial coefficients of these powers lie in $\mathbb Z_{(7)}$, as verified in the proof of Lemma~\ref{lem:mix}. Commuting the positive exponential past the generating series for $S_{h,m}$ gives the factor $(1-u/t)^{B_i(\beta,h)}$, where $u$ is the variable of that series. Thus both exponentials preserve the integral form after extension to $\mathbb Z_{(7)}$, and their coefficients can be reduced to $k$. On the lattice component indexed by $\gamma$, the vertex operator of $e^\alpha$ is
\[
 Y'(e^\alpha,z)=
 E_2^-(\alpha_2,z) E_2^+(\alpha_2,z)
 E_5^-(\alpha_5,z^7) E_5^+(\alpha_5,z^7)
 e_\alpha\,z^{B'(\alpha,\gamma)} .
\]
For tensor product vectors with Heisenberg factors, vertex operators are obtained by taking Hasse derivatives and normally ordered products in each factor. We differentiate in the variable of the second factor before substituting $z^7$. The same definition applies to $\mathcal M_L$ and $\mathcal M_{L+\eta_0}$. The bilinear form on each Heisenberg algebra is that of the corresponding root lattice; $B'$ is used only to combine the powers of the formal variables and to determine the cocycle commutator.

\begin{lemma}\label{lem:mix}
The map $Y'$ defines a vertex algebra structure on $\mathcal M_L$ and a module structure on $\mathcal M_{L+\eta_0}$. Finite sums $\sum\limits_i z^iY'(a_i,z)$ of vertex operators acting on both spaces are closed under the $n$th product of formal series for every integer $n$. Any such sum that acts as zero on $\mathcal M_L$ also acts as zero on $\mathcal M_{L+\eta_0}$.
\end{lemma}
\begin{proof}
Let $\mathcal V_\Lambda$ be the reduction of the ordinary lattice integral form for $(L,B')$ on the lattice or coset $\Lambda$, with the cocycle chosen above \citep{McRae}. Since $[L:A_2\oplus A_5]=3$, the two root lattice bases together are a basis of $L$ over $\mathbb Z_{(7)}$. They give the complete symmetric function generators of this localized integral form: the identity $H_{h+h'}(t)=H_h(t)H_{h'}(t)$ gives the change of basis by binomial expansion. Here $H_h(t)=E^-(h,t)$ in the ordinary lattice construction. If $r\in\mathbb Z_{(7)}$, then $\binom rj\in\mathbb Z_{(7)}$, by continuity of the binomial polynomial and density of the nonnegative integers in $\mathbb Z_7$.

On each lattice component define a map $Q_\Lambda:\mathcal V_\Lambda\to\mathcal M_\Lambda$. It preserves the lattice vector and the first Heisenberg factor. On the second factor, for $h$ in the chosen basis of $A_5$, it sends $[t^m]H_h(t)$ to $S_{h,m/7}$ if $7\mid m$, and to zero otherwise, and it acts multiplicatively on the oscillator polynomials. Thus $Q_\Lambda(H_h(t))=E_5^-(h,t^7)$ for $h\in A_5$. The same identity holds for second components in $A_5^*$ by binomial expansion. When an ordinary positive exponential with index $\beta$ acts on $H_h(t)$, the contraction factor for $h\in A_5$ becomes
\[
 (1-t/z)^{B'(\beta,h)}
 =(1-t^7/z^7)^{B_5(\beta_5,h)}
\]
in $k[[t/z]]$. The first factor is unchanged. Consequently $Q_\Lambda$ intertwines the ordinary exponential vertex operators with the mixed exponential vertex operators, including their action on lattice vectors, since the exponent $B'(\beta,\gamma)$ and the cocycle are the same.

For the other vertex operators, use the coefficients of $\prod_{i=1}^l H_{h_i}(t_i)e^\alpha$, with each $h_i$ in one of the two root lattice bases. Put $t_0=0$, $\beta_i=h_i$ for $i\geq1$, and $\beta_0=\alpha-\sum_{i=1}^l h_i$. The ordinary lattice formula on the component of charge $\gamma$ gives the operator of this generating series as
\[
 \left(\prod_{i=0}^l E^-(\beta_i,z+t_i)\right)
 \left(\prod_{i=0}^l E^+(\beta_i,z+t_i)\right)
 e_\alpha \prod_{i=0}^l(z+t_i)^{B'(\beta_i,\gamma)} .
\]
Indeed, in the ordered product of the exponential vertex operators at $z+t_i$, divide out the internal cocycle factors and the powers $(t_i-t_j)^{B'(\beta_i,\beta_j)}$. At the vacuum these factors give the same normalization for the state $\prod_{i=1}^l H_{h_i}(t_i)e^\alpha$. The iterate formula gives the displayed operator, expanded in the $t_i$. Its coefficients preserve the localized integral form by the binomial contraction formula.

If $h_i\in A_5$, after applying $Q_\Lambda$ the $i$th exponential factors use the variable $(z+t_i)^7=z^7+t_i^7$. Its scalar factor uses the same substitution, since $B'(h_i,\gamma)=7B_5(h_i,\gamma_5)$. For $h_i\in A_2$ the variable is unchanged. Thus the coefficient of a power of $t_i$ with exponent not divisible by $7$ vanishes for $h_i\in A_5$. The remaining coefficients give exactly the mixed operators of the images of the states. On the spanning coefficients this proves
\[
 Q_\Lambda\bigl(Y_{\mathcal V_\Lambda}(a,z)b\bigr)
   =Y'\bigl(Q_L a,z\bigr)Q_\Lambda b .
\]
The maps are surjective. Taking $\Lambda=L$ and then $\Lambda=L+\eta_0$ gives the vertex algebra and module identities for $Y'$, respectively. Write $E(z)a=Y'(a,z)\one$; its constant term is the identity.

Write $a_{(n)}'b$ for the $n$-th product with respect to $Y'$. Expanding the factor $z^i$ of the first formal series in the difference $u$ of the two variables gives
\[
 (z^iY'(a,z))_{(n)}(z^jY'(b,z))
 =\sum\limits_{r\geq0} \binom ir z^{i+j-r}Y'(a_{(n+r)}'b,z).
\]
Lower truncation makes the sum on the right finite for each $n$. Finally, if $\sum\limits_i z^iY'(a_i,z)$ acts as zero on the vacuum module $\mathcal M_L$, then applying it to $\one$ gives $E(z)\sum\limits_i z^ia_i=0$. Multiplying by the formal inverse $E(z)^{-1}$ shows that every $a_i$ is zero. Hence the series also acts as zero on the module for the lattice coset $L+\eta_0$.
\end{proof}

\subsubsection{Vertex operators for the short roots}

Let $a(z),b(z)$ be odd generating operators with singular product $(z-w)^{-2}$; equivalently, their modes satisfy $\{a_m,b_n\}=m\delta_{m+n,0}$. In characteristic $7$, omit the modes whose indices are divisible by $7$. Their defining pairings with every mode vanish, so the remaining modes still satisfy the same relations. Writing the modes in residue classes gives six pairs of mutually dual Clifford generators $\xi_r^\pm$, with $1\leq r\leq6$, normalized as follows:
\begin{equation}\label{eq:splitab}
 a(z)=\sum\limits_{r=1}^6 z^{6-r}\xi_r^+(z^7),\qquad
 b(z)=\sum\limits_{r=1}^6 r z^{r-1}\xi_r^-(z^7).
\end{equation}
This formula determines the pairing of the two sets of odd generators. Set
\[
 T=-:ab:,\qquad W=:\partial a\,b:-:a\,\partial b:,\qquad
 \Psi_+=:a\partial a:,\quad \Psi_-=:b\partial b: .
\]
Here $\partial$ is the formal derivative. The lattice realization of these six pairs of Clifford generators expresses $\Psi_\pm$ as sums of vertex operators associated with the lattice vectors $\pm(\epsilon_r+\epsilon_s)$. Since the ordinary derivative of $z^7$ vanishes, differentiating \eqref{eq:splitab} gives the following coefficients for $r<s$, respectively:
\[
 (r-s)z^{11-r-s},\qquad rs(s-r)z^{r+s-3}.
\]
Remove the common diagonal lattice component $\pm\frac{\mu_6}{3}$. From the lattice vectors $\pm\epsilon_i$ associated with the other three pairs of Clifford generators, remove the component $\pm\frac{\mu_3}{3}$. Combining the projected indices gives the operators
\begin{align}
 U_i^+(z)&=\sum\limits_{1\leq r<s\leq6} (r-s)z^{11-r-s}
       Y'(e^{(\lambda_i,\nu_{rs})},z), \label{eq:short+}\\
 U_i^-(z)&=\sum\limits_{1\leq r<s\leq6} rs(s-r)z^{r+s-3}
       Y'(e^{-(\lambda_i,\nu_{rs})},z). \label{eq:short-}
\end{align}
With this choice of representatives, the exponential vectors in \eqref{eq:short+} and \eqref{eq:short-} are the images of the basis elements indexed by $(\epsilon_i,\epsilon_r+\epsilon_s)$ and $-(\epsilon_i,\epsilon_r+\epsilon_s)$, respectively.

\begin{proposition}\label{prop:ope}
On $\mathcal M_L$ and $\mathcal M_{L+\eta_0}$, the operators associated with the long roots and the Cartan elements of $A_2$, together with $X_i^+=U_i^+$ and $X_i^-=5U_i^-$, give a level-one action of $\widehat{\mathfrak g}$. Every $\widehat{\mathfrak g}$-submodule is stable under the affine modes of $A_2$ and $A_5$.
\end{proposition}
\begin{proof}
Put $u=z-w$. In $\Psi_+(z)\Psi_-(w)$, Wick's formula gives the following four single contractions. The two operators in each normally ordered product are evaluated at $z,w$, respectively.
\[
\begin{array}{c|l}
\text{Contracted operators}&\text{Single contraction term}\\\hline
 a,\ b&-u^{-2}:\partial a(z)\partial b(w):\\
 a,\ \partial b&2u^{-3}:\partial a(z)b(w):\\
 \partial a,\ b&-2u^{-3}:a(z)\partial b(w):\\
 \partial a,\ \partial b&6u^{-4}:a(z)b(w):
\end{array}
\]
The two double contractions give $-u^{-2}(-6u^{-4})=6u^{-6}$ and $(2u^{-3})(-2u^{-3})=-4u^{-6}$. Expanding the single contraction terms at $w$ gives coefficients $6:ab:$ and $8:\partial a\,b:-2:a\partial b:$ at $u^{-4}$ and $u^{-3}$, respectively. Thus
\begin{equation}\label{eq:wick}
 \Psi_+(z)\Psi_-(w)
 =2u^{-6}-6T(w)u^{-4}+(5W(w)-3\partial T(w))u^{-3}
  + \text{terms of degree at least }-2\text{ in }u.
\end{equation}
For products with equal signs, Taylor expansion suffices. The factors $a(w),\partial a(w)$ are already present, so the derivatives from $a(z),\partial a(z)$ must have distinct orders of at least $2$. The lowest power is $u^4$. Ordering the factors by derivative order gives the combined coefficient $\frac1{2!2!}-\frac1{3!}=\frac1{12}$ of $:\!a\partial a\partial^2 a\partial^3 a\!:$; replace $a$ by $b$ for the product with two minus signs.

Before projecting away the diagonal lattice components, multiply by the corresponding vertex operators for the other three pairs of Clifford generators. These operators contribute $u^{-1}$ for opposite signs with equal indices and $u$ for equal signs with equal indices. For distinct indices they contribute no factor of $u$. The removed diagonal component has squared norm $\frac13+7\cdot\frac23=5$ with respect to $B'$. The diagonal contraction factor is $u^{-5}$ for opposite signs and $u^5$ for equal signs. Dividing by these factors gives the following lowest exponents:
\[
 \begin{array}{c|cc}
 & i=j & i\ne j\\ \hline
 \text{Opposite signs} & -6-1+5=-2 & -6+5=-1\\
 \text{Equal signs} & 4+1-5=0 & 4-5=-1 .
 \end{array}
\]
For opposite signs and equal indices, the coefficient at $u^{-2}$ is $2$, and the Cartan term in the coefficient at $u^{-1}$ is $2\lambda_i$ after subtracting the diagonal contribution $\frac{\mu_3}{3}$. In the second factor, the first term of positive degree in the diagonal Heisenberg exponential has order $u^7$. For opposite signs and distinct indices, the coefficient is $2E_{ij}$, where $E_{ij}$ denotes the operator associated with the corresponding $A_2$ root vector.

We next compute the coefficient of $u^{-1}$ for equal signs. Let $C=\{1,\ldots,6\}\setminus\{r,s\}$, where $r<s$, and let $V(C)$ be the Vandermonde product on $C$ in increasing order. The permutation that places $r,s$, in that order, in the last two positions has sign $\epsilon_C=(-1)^{11-r-s}$. In $k=\mathbb F_7$, we have
\[
 V(1,\ldots,6)
 =\prod\limits_{j=2}^6\prod\limits_{i=1}^{j-1}(j-i)
 =\prod\limits_{j=1}^5 j!
 =1\cdot2\cdot(-1)\cdot3\cdot1=1 .
\]
Evaluating the derivative of $x^6-1$ at $r,s$ now gives
\[
 \epsilon_C=V(C)(s-r)\prod\limits_{c\in C}(r-c)(s-c)
           =-\frac{V(C)}{rs(s-r)}.
\]
The cocycle definition gives $\varepsilon_6(\mu_6,-\epsilon_r-\epsilon_s)=(-1)^{-(6-r)-(6-s)}=-\epsilon_C$. Together with the leading Taylor coefficient $\frac1{12}$, this gives the coefficient $\frac{rs(s-r)}{12}$ for the complementary pair in the product with two plus signs. The product with two minus signs contributes the additional factor $\prod\limits_{c\in C}c=-\frac1{rs}$, giving $\frac{r-s}{12}$. For distinct $i,j,\ell$, the equality $\lambda_i+\lambda_j=-\lambda_\ell$ explains the change of sign of the short root. Comparing the complementary coefficients with \eqref{eq:short+} and \eqref{eq:short-}, we obtain $\frac1{12}U_\ell^-$ and $\frac1{12}U_\ell^+$, respectively, each multiplied by the alternating sign $\varepsilon_{ij\ell}$ on the indices $i,j,\ell$, where $\varepsilon_{123}=1$. After rescaling to $X_i^+=U_i^+$ and $X_i^-=5U_i^-$, the two coefficients for equal signs become $\frac1{12\cdot5}=2$ and $\frac{25}{12}=-2$, while the coefficient for opposite signs changes from $2$ to $5\cdot2=3$. The coefficients at $u^{-1}$ are therefore
\[
 2\varepsilon_{ij\ell}X_\ell^-,\qquad
 -2\varepsilon_{ij\ell}X_\ell^+,\qquad
 3(E_{ij}-\delta_{ij}\frac I3),
\]
for the products with signs $++$, $--$, and $+-$, respectively. The coefficient at $u^{-2}$ for opposite signs is $3\delta_{ij}$. Here $I$ is the identity matrix of order three, and $E_{ii}-\frac I3$ denotes the operator associated with the Cartan element $\lambda_i$. For $i\ne j$, the cocycle gives $E_{ij}=(-1)^{[i>j]}Y'(e^{(\lambda_i-\lambda_j,0)},z)$, where $[i>j]$ is $1$ if $i>j$ and $0$ otherwise. The pairing of this lattice vector with $\pm(\lambda_l,\nu_{rs})$ is $\pm(\delta_{il}-\delta_{jl})$. Thus the only poles are simple, for $l=j$ in the positive case and $l=i$ in the negative case. Evaluating the cocycle gives
\[
 (E_{ij})_{(0)}X_l^+=\delta_{jl}X_i^+,\qquad
 (E_{ij})_{(0)}X_l^-=-\delta_{il}X_j^-.
\]
Take the short simple root $\lambda_3$ and the long simple root $\lambda_2-\lambda_3$. The coefficients at $u^{-1}$ above give the relations for each simple root, its opposite, and its coroot. The mixed and Serre relations follow from the absence of the corresponding weights from the root set
$\{\pm\lambda_i,\lambda_i-\lambda_j:i\ne j\}$. The commutator of coefficient operators of these mutually local series satisfies the Jacobi identity. The root relations thus give the split Lie algebra $\mathfrak g$. The product of the vertex operators for opposite long roots has coefficient $1$ at $u^{-2}$, so the action has level one.

For equal indices and opposite signs, removing the two diagonal directions multiplies the contraction by $u^5$. Together with the $u^{-1}$ from the first factor, this gives the factor $u^4$. The first projected factor contributes the series $\sum_{j\ge0}u^jY'(S_j,w)$, where $S_0=\one$ and $Y'(S_1,w)$ is the Cartan vertex operator for $\lambda_i$. The neutral diagonal factor removed from the second lattice is the identity modulo $u^7$, since it uses $(w+u)^7=w^7+u^7$. Multiplying \eqref{eq:wick} by these factors and by the scalar $5$ gives the constant and linear coefficients
\[
 5(2S_2-6T),\qquad 5(2S_3-6:\lambda_i T:+5W-3\partial T).
\]
Here $S_j$ is the coefficient of $u^j$ in the series $E_2^-(\lambda_i,u)$ of the $A_2$ factor. The vertex operators of $S_2$ and $S_3$ are obtained by taking products of the vertex operators of the $A_2$ Cartan vectors. By Lemma~\ref{lem:mix}, the two displayed coefficients are the $(-1)$st and $(-2)$nd products of $X_i^+$ and $X_i^-$, respectively. The first identity gives $T$. Substitution in the second gives $W$. Every $\widehat{\mathfrak g}$-submodule is stable under the modes of $S_2,S_3$ and the two coefficient operators: the iterate formula expresses their modes as sums of products of modes preserving the submodule, with only finitely many terms on each vector. The same argument applies to $:\lambda_i T:$, and the modes of $\partial T$ are scalar multiples of modes of $T$. Hence the submodule is stable under all $T_m,W_m$.

Write $J_{rs}(t)=\sum_n J_{rs}(n)t^{-n-1}=:\xi_r^+(t)\xi_s^-(t):$. If $r\ne s$, this is a nonzero scalar multiple of the vertex operator for the root vector $\epsilon_r-\epsilon_s$ in $A_5$. For $r=s$ it is the operator for $\epsilon_r$ in the auxiliary space. Let $T_m,W_m$ denote the coefficients of $z^{-m-2}$ and $z^{-m-3}$, respectively. Substituting \eqref{eq:splitab} and differentiating the monomials in $z$ gives
\[
 T_m=-\sum_{\substack{r,s,n\\r-s+7n=m}}sJ_{rs}(n),\qquad
 W_m=-\sum_{\substack{r,s,n\\r-s+7n=m}}s(r+s)J_{rs}(n),
 \qquad 1\le r,s\le6.
\]
When $7\mid m$, only $r=s$ occurs, and the sums have trace zero since $\sum_{r=1}^6 r=\sum_{r=1}^6 r^2=0$ in $k$. Thus the formulas use only the $A_5$ factor after removing the diagonal direction. In particular, the adjoint action of $W_0$ on $J_{rs}(n)$ for $r\ne s$ has eigenvalue $2(s^2-r^2)$. If $7\nmid m$, the residue of $r-s$ is fixed and nonzero in the sum for $T_m$. Hence the eigenvalue determines $r+s$ in $k$, and therefore determines the ordered pair $(r,s)$. Applying polynomials in $\operatorname{ad}W_0$ to $T_m$ gives each $J_{rs}(n)$, since $s\ne0$ in $k$. Their brackets with the opposite root modes at index zero give all Cartan modes. This proves the submodule stability on both lattice spaces.
\end{proof}

\subsection{The affine vacuum quotient and its module of highest weight 4}\label{sec:desc}

\subsubsection{Degrees and the three coset components}

On the components of $\mathcal M_L$ and $\mathcal M_{L+\eta_0}$ indexed by $a=(a_2,a_5)$, assign the rational degree $D$ by
\[
 D=L_0^{A_2}+7L_0^{A_5}+\sum\limits_{r=1}^6(\frac72-r)\,(\epsilon_r,a_5),
\]
where the first two terms use the usual lattice degrees, and the last term depends on the component $a_5$. The lattice vectors that occur in the operators associated with positive and negative short roots have degrees $12-r-s$ and $r+s-2$, respectively. With the powers of $z$ in \eqref{eq:short+} and \eqref{eq:short-}, the coefficient of $z^{-n-1}$ therefore changes the degree by $-n$. The same holds for the operators associated with long roots and Cartan elements.

For an integral lattice $A$, write $A^*=\{\gamma\in\mathbb Q\otimes_\mathbb Z A:(\gamma,A)\subseteq\mathbb Z\}$ for its dual lattice and call $A^*/A$ its discriminant group. Use $\mathbb Z/6\mathbb Z$ and $\mathbb Z/3\mathbb Z$ to label the cosets of $A_5$ and $A_2$ in their dual lattices, respectively. The three cosets that make up $L$ are then $(0,0),(1,2),(-1,-2)$; those of $L+\eta_0$ can be written as $(0,3),(1,-1),(-1,1)$.

To compute the lowest degrees in the auxiliary module for the six pairs of Clifford generators, use the integer representatives $q$ listed below. By \eqref{eq:splitab}, the degrees of the exterior algebra generators of each sign run once through the positive integers not divisible by $7$. Since $|q|\leq3$, taking the $|q|$ negative modes of lowest degree with the appropriate sign gives the lowest degree $\frac{|q|(|q|+1)}2$ in the auxiliary module. Adding a factor of the opposite sign requires adding a further factor of the original sign, so the degree strictly increases.

For fixed $q$, the diagonal lattice component is $\frac{q\mu_6}{6}$. Its linear correction term is zero, and its Heisenberg part has lowest degree zero. To extract the $A_5$ factor, we subtract $\frac{7q^2}{12}$. The lowest degree in the $A_2$ factor is $0$ in the zero coset and $\frac13$ in each of the other two cosets. The resulting degrees are indexed below by the $A_2$ cosets:
\[
 \begin{array}{c|rrr}
 A_2\text{ coset index} &0&1&-1\\ \hline
 L:\ q &0&2&-2\\
 L:\ \text{minimum of } D&0&3-\frac73+\frac13=1&3-\frac73+\frac13=1\\ \hline
 L+\eta_0:\ q &3&-1&1\\
 L+\eta_0:\ \text{minimum of }D
    &6-\frac{21}{4}=\frac34
    &1-\frac7{12}+\frac13=\frac34
    &1-\frac7{12}+\frac13=\frac34
 \end{array}
\]
In each component, the degrees differ from the lowest degree by nonnegative integers. Consequently the positive affine modes annihilate the lowest-degree subspaces. The nonnegative modes of the operators for the short roots also annihilate the vacuum, since the factors $z^{11-r-s}$ and $z^{r+s-3}$ are nonnegative powers.

\subsubsection{The affine vacuum module and the maximal graded ideal}

Let $k_1$ be the one-dimensional $\mathfrak g[t]\oplus k\mathbf k$-module on which $\mathfrak g[t]$ acts trivially and $\mathbf k$ acts as $1$. The underlying affine module of the universal affine vacuum vertex algebra $U$ at level one is $U(\widehat{\mathfrak g})\otimes_{U(\mathfrak g[t]\oplus k\mathbf k)}k_1$, with vacuum $1\otimes1$.

The Gram determinants of $A_2$ and $A_5$ are $3$ and $6$. Over $\overline k$, the lattice modules for their dual lattice cosets are therefore irreducible by the theorem of Zhao and Mu \citep{ZMLattice}. In each factor, the exponential vectors for the positive and negative simple roots generate its lattice vertex algebra. Leading coefficients give the other lattice exponential vectors, and products for opposite roots give the complete symmetric function generators of the Heisenberg factor \citep{McRae,HJ}.

\begin{lemma}\label{lem:affine-coset-components}
Under the affine modes of the two lattice factors, the three coset components of each of $\mathcal M_L$ and $\mathcal M_{L+\eta_0}$ are irreducible and pairwise nonisomorphic.
\end{lemma}
\begin{proof}
Work first over $\overline k$, and let $N$ be a coset module for one lattice factor, with the top level in degree zero. Every affine submodule is stable under the modes of the root exponential vectors and hence, by the iterate formula, under all lattice vertex operators. Thus $N$ is irreducible for the affine modes.

For $0\ne v\in N(m)$, there is an element $P$ of degree $-m$ in the affine enveloping algebra such that $Pv\ne0$ in $N(0)$. In PBW order each term is $P^-P^0P^+$, with negative, zero, and positive modes, respectively. If $P^-$ is nontrivial, then $P^+$ lowers the degree by more than $m$, so that term vanishes. It follows that some product $P^+$ of positive modes has
\[
 0\ne P^+v\in N(0),\qquad \deg P^+=-m.
\]
At $m=0$ the same PBW argument shows that the top level is irreducible for the zero modes.

For a nonzero vector $w\in N_1\otimes N_2$, take its highest nonzero component $w_{m_1,m_2}$ in the lexicographic order on pairs of degrees. In each factor the products $P_i^+$ of degree $-m_i$ separate points of $N_i(m_i)$. Hence some pair satisfies
\[
 0\ne (P_1^+\otimes P_2^+)w=(P_1^+\otimes P_2^+)w_{m_1,m_2}
      \in N_1(0)\otimes N_2(0).
\]
The top level is irreducible for the direct sum of the zero-mode Lie algebras over $\overline k$ and generates the tensor product. This proves irreducibility over $\overline k$ and hence over $k$. The simultaneous kernel of the positive modes on both factors is the tensor product of their top levels, by the same degree-lowering argument. In either space the three $A_2$ top levels are the trivial module, the natural module, and its dual. They distinguish the three components.
\end{proof}

\begin{proposition}\label{prop:common-affine-quotient}
The lattice space $\mathcal M_L$ is an irreducible level-one vacuum module for $\widehat{\mathfrak g}$.
Let $I$ be the unique maximal proper graded submodule of $U$. Then $I$ is a graded vertex ideal,
the underlying affine module of $U/I$ is isomorphic to $\mathcal M_L$, and the $U$-module action on $\mathcal M_{L+\eta_0}$ also factors through $U/I$.
\end{proposition}
\begin{proof}
By Proposition~\ref{prop:ope} and Lemma~\ref{lem:affine-coset-components}, any $\widehat{\mathfrak g}$-submodule of $\mathcal M_L$ is a direct sum of some of its coset components under the affine actions of the two root lattices. The terms with $\{r,s\}=\{5,6\}$ in \eqref{eq:short+} and $\{r,s\}=\{1,2\}$ in \eqref{eq:short-} show that $X_i^+(-1)\one$ and $X_i^-(-1)\one$ are nonzero vectors in the coset components $(1,2)$ and $(-1,-2)$, respectively. The affine bracket from Proposition~\ref{prop:ope} gives
\[
 X_i^+(1)X_j^-(-1)\one=3\delta_{ij}\one,\qquad
 X_i^-(1)X_j^+(-1)\one=3\delta_{ij}\one .
\]
These actions connect all three coset components, so the vacuum module $\mathcal M_L$ is irreducible.

Jiao, Li, and Mu \citep{JLM} show that a locally truncated affine module on which the central element acts as a fixed scalar carries a module structure for the corresponding universal affine vertex algebra, with its vertex operators uniquely determined by the affine modes. Both $\mathcal M_L$ and $\mathcal M_{L+\eta_0}$ are locally truncated because their degrees are bounded below. We first apply the construction over $\overline k$; the PBW basis identifies the universal affine vertex algebra there with $U\otimes_k\overline k$. The modes of each generator $A(-1)\one_U$ preserve the original $k$-spaces. For a PBW vector in $U$, the iterate formula expresses each mode, on a fixed vector, as a finite sum of products of generator modes with coefficients in $k$. Thus every mode of $U$ preserves the original spaces, and the vacuum and Jacobi identities restrict to them. This gives the $U$-module structures over $k$. All nonnegative affine modes annihilate the vacuum. Induction therefore gives the graded affine module homomorphism
\[
 \varphi:U\longrightarrow\mathcal M_L,\qquad \one_U\longmapsto\one .
\]
It is surjective by irreducibility. Since $U$ is generated by the vectors $A(-1)\one_U$ ($A\in\mathfrak g$), the iterate formula shows that $\varphi$ is also a $U$-module homomorphism, and $I=\ker\varphi$ is the unique maximal proper graded submodule of $U$. Indeed, $U(0)=k\one_U$, so the sum of all proper graded submodules has zero intersection with the degree-zero subspace.

By the argument of Jiao, Li, and Mu \citep{JLM}, if the vacuum spans the degree-zero subspace of a vertex algebra graded by nonnegative integers, then the maximal graded submodule with zero intersection with that subspace is a graded vertex ideal. We verify the required translation stability of $I$ under all divided powers. Write $\mathcal D^{(j)}a=a_{-j-1}\one_U$. Then
\[
 x(m)\mathcal D^{(j)}v
 =\sum\limits_{i=0}^j\binom mi\mathcal D^{(j-i)}x(m-i)v
 \qquad(x\in\mathfrak g,\ v\in I).
\]
Hence $\sum\limits_{j\ge0}\mathcal D^{(j)}I$ is an affine submodule. Since translation raises degree, this submodule still has zero intersection with the degree-zero subspace and hence equals $I$. By skew-symmetry, $I$ is also a right ideal. Thus $U/I$ is an affine vacuum vertex algebra with no nonzero proper graded ideals. For $a\in I$ and $b\in U$, we have
\[
 Y_{\mathcal M_L}^{U}(a,z)\varphi(b)=\varphi(Y_U(a,z)b)=0 .
\]
Here $Y_{\mathcal M_L}^{U}$ is the $U$-module structure determined by the action of the affine modes.

Write any $a\in U$ as a linear combination of products of negative modes. By the operator product formula of Lemma \ref{lem:mix}, evaluating the iterate on either space gives the same finite sum $\sum\limits_i z^iY'(a_i,z)$, where $a_i\in\mathcal M_L$. For $a\in I$, the preceding equality shows that the sum acts as zero on the vacuum module $\mathcal M_L$. As in the proof of that lemma, applying the operator to the vacuum gives $a_i=0$ for all $i$, so the operator also acts as zero on $\mathcal M_{L+\eta_0}$. Thus $\mathcal M_{L+\eta_0}$ is a $U/I$-module.
\end{proof}

\subsubsection{The top level of dimension 7 and the original Virasoro module}

\begin{proposition}\label{prop:weight-four-module}
The space $\mathcal M_{L+\eta_0}$ is irreducible as a $U/I$-module, with top level the $7$-dimensional natural $\mathfrak g$-module $E$.
As an affine module, it is isomorphic to $W_4/R_4$ with the affine action. The original Virasoro vertex operator action on $W_4/R_4$ factors through $V$.
Write $M$ for the resulting irreducible graded $V$-module. On its one-dimensional top level, $L(0)$ acts as $4$.
\end{proposition}
\begin{proof}
Put $N=\mathcal M_{L+\eta_0}$, with its lowest degree $\frac34$ placed in relative degree zero. As an $A_2$-module, $N(0)$ is the sum of the trivial module, the natural module, and its dual. Set
\[
 \alpha_i^+=(\lambda_i,\nu_{23}),\qquad
 \alpha_i^-=-(\lambda_i,\nu_{45}).
\]
For either sign, $B'(\alpha_i^\pm,\eta_0)=-7$ and $B'(\alpha_i^\pm,\alpha_i^\pm)=10$. The relevant terms of $X_i^\pm$ in \eqref{eq:short+} and \eqref{eq:short-} have prefactor $z^6$; the reverse terms of $X_i^\mp$ have prefactor $z^2$. The powers at the two lattice vectors are therefore $z^{6-7}$ and $z^{2+7-10}$, respectively. The coefficients of these terms and the cocycle factors are nonzero, and the indicated pairs are the only ones that give the target lattice vectors. Hence
\[
 X_i^\pm(0)e^{\eta_0}\in k^\times e^{\eta_0+\alpha_i^\pm},
 \qquad
 X_i^\mp(0)e^{\eta_0+\alpha_i^\pm}\in k^\times e^{\eta_0}.
\]
These maps connect the three distinct irreducible $A_2$ summands and prove that $N(0)$ is irreducible for $\mathfrak g$.

Take $\alpha=\lambda_3$ and $\beta=\lambda_2-\lambda_3$ as the simple roots. Their positive and negative root operators correspond to $A,F$ and $B,G$, respectively. In $N(0)$ and $E$, each weight space is one-dimensional. The arrows in the following diagram give the action of the negative simple root operators:
\[
 -\lambda_1\xrightarrow{\alpha}\lambda_2
 \xrightarrow{\beta}\lambda_3\xrightarrow{\alpha}0
 \xrightarrow{\alpha}-\lambda_3\xrightarrow{\beta}-\lambda_2
 \xrightarrow{\alpha}\lambda_1 .
\]
The pairings with $3\lambda_3$ and $\lambda_2-\lambda_3$ agree with the diagonal entries of $H,K$ on $e_6,\ldots,e_0$. The seven pairs are distinct in $k$. Comparing these pairs shows that the simple root operators act along the indicated arrows and that $-\lambda_1$ is a highest weight with coroot coordinates $(1,0)$. On a simple root string of highest coroot value $r\in\{1,2\}$, with highest-weight vector $v$, the positive and negative root operators $e,f$ satisfy
\[
 e f^jv=j(r-j+1)f^{j-1}v\qquad(1\le j\le r).
\]
The coefficients are nonzero in $k$. Starting with a highest-weight vector in each module and applying the negative simple root operators along the diagram gives bases in which the simple root operators agree. Thus $N(0)\cong E$ over $k$.

Every nonzero affine submodule of $N$ contains an entire coset component by Proposition~\ref{prop:ope} and Lemma~\ref{lem:affine-coset-components}. The two zero-mode identities then give the top levels of all three components, which generate $N$ under the modes of the lattice factors. Thus $N$ is irreducible and generated by $N(0)$. By Proposition~\ref{prop:clifford-cyclic}, $W_4/R_4$ has the same affine top level at level one. Both modules are the unique irreducible graded quotient of the affine module induced from this top level. The resulting affine isomorphism
\[
 N\xrightarrow{\ \sim\ } W_4/R_4
\]
intertwines the vertex operators of the generators $A(-1)\one_U$, and hence all those of $U$ by the iterate formula. In particular, $Y^U(a,w)=0$ on $W_4/R_4$ for $a\in I$, since the action on $N$ factors through $U/I$.

Let $\rho:U\to W_{\mathrm{vac}}$ be the affine vacuum map. Then $I=\rho^{-1}(R_0)$. On the affine generators, and hence on all states by the iterate formula, $Y_{\mathrm b}(\rho(a),w)=Y^U(a,w)$ on $W_4/R_4$. For $r\in R_0$, choose $a\in I$ with $\rho(a)=r$. This gives $Y_{\mathrm b}(r,w)=0$. By \eqref{eq:fold} and stability of $R_0$ under the coefficients of $g(z)$, we obtain
\[
 Y_{\mathrm o}(r,z)=Y_{\mathrm b}(g(z)r,z^7)=0
 \qquad (r\in R_0)
\]
on $W_4/R_4$. Thus the original Virasoro action gives an irreducible graded $V=W_{\mathrm{vac}}/R_0$-module. Its top level is $ke_0$, with $L(0)e_0=4e_0$.
\end{proof}

\begin{corollary}\label{cor:zhu-zero-explicit}
$A(V)=k[x]/(x(x-4))\cong k^2$.
\end{corollary}
\begin{proof}
The module $M$ gives a second one-dimensional representation of $A(V)$. In the presentation from Section \ref{sec:zhu}, these two representations have eigenvalues $0,4$ for $x$, respectively, and the relation then gives the asserted isomorphism.
\end{proof}

\subsection{The correspondence between weak modules for the two vertex algebras}\label{sec:weak}
Let $C=U/I$ be the affine vacuum vertex algebra of type $G_2$ at level one, with no nonzero proper graded ideals, constructed in Subsection~\ref{sec:desc}. In the preceding subsection we identified $C$, regarded as a module for itself, with the space $\mathcal M_L$ obtained from the lattice construction. On this common vector space, let $Y'$ denote the vertex operators from the lattice construction and $Y_C$ those determined by the affine generators. In the correspondence with $V$, we substitute $w=z^7$ in the vertex operators of $C$. We extend the correspondence to arbitrary weak modules.

\begin{lemma}\label{lem:weak-old}
The categories of weak modules for the original Virasoro vertex algebra $V$ and for $C$ are equivalent, and the equivalence preserves the underlying vector spaces. If $Y_{\mathrm{o}}^N$ is the action on a weak $V$-module, the corresponding weak $C$-module action is given by
\[
 Y_C^N(a,z^7)=Y_{\mathrm{o}}^N(g(-z)a,z)
\]
The inverse transformation is $Y_{\mathrm{o}}^N(a,z)=Y_C^N(g(z)a,z^7)$.
If $N$ has an integer grading compatible with the original $V$-module action and $X\in\mathfrak g$ has index shift $d$, then $J_X(m)$ changes that degree by $-7m+d$.
\end{lemma}
\begin{proof}
The two quotients in Subsection~\ref{sec:desc} identify the underlying vector spaces of $V,C$ as modules for themselves. Let $E_{\mathrm c}$ be the coefficient of $z$ in $g(z)$. On the Clifford generators it is given by
\[
 E_{\mathrm c}e_{7q+i}=
 \begin{cases}
 (i+1)e_{7q+i+1},&0\le i<6,\\
 0,&i=6.
 \end{cases}
\]
The original translation operator $L(-1)$ has the same action, since its coefficient on $e_{7q+i}$ is $7q+i+1=i+1$ in $k$. Both operators act as derivations on exterior products and hence agree on the quotients. Since $\partial_z g(-z)=-E_{\mathrm c}g(-z)$, the translation identity for modules gives
\[
 \partial_zY_{\mathrm{o}}^N(g(-z)a,z)=0 .
\]
The formal series therefore involves only integer powers of $z^7$ and is lower truncated as a series in $w=z^7$.

We first verify covariance under $g$ on the vacuum module. The binomial formula gives $g(t)g(s)=g(t+s)$. By Subsection~\ref{sec:fold}, $g(t)$ preserves $W_{\mathrm{vac}}$ and $R_0$. It also preserves the pairing and the decomposition into positive and negative Clifford modes in the new presentation. The normally ordered expression for the vertex operator of an affine generator $X$ then gives
\[
 g(t)J_X(w)g(-t)=J_{g(t)Xg(-t)}(w).
\]
The operator $g(t)$ fixes the vacuum. If the covariance identity holds for two vectors, it also holds for every vertex algebra product of those vectors. Since these vectors generate $C$, the identity descends to the quotient, giving $g(t)Y_C(a,w)g(-t)=Y_C(g(t)a,w)$.

To verify weak associativity, set $z_1=z_2+u$ and fix a module vector. For the finitely many vector coefficients of $g(-z_1)a$ and $g(-z_2)b$, choose a common exponent for weak associativity and increase it to $7r$, so that the multiplier $(z_2+u)^{7r}$ is a power of $w_2+w_0$ after substitution. By \eqref{eq:fold} and covariance,
\begin{align*}
 Y_{\mathrm{o}}\bigl(g(-z_2-u)a,u\bigr)g(-z_2)b
 &=Y_C\bigl(g(-z_2)a,u^7\bigr)g(-z_2)b\\
 &=g(-z_2)Y_C(a,u^7)b .
\end{align*}
Under $w_2=z_2^7$ and $w_0=u^7$, the ordered product and the iterate for the proposed action on $N$ are, respectively,
\[
\begin{aligned}
 &Y_{\mathrm{o}}^N(g(-z_2-u)a,z_2+u)Y_{\mathrm{o}}^N(g(-z_2)b,z_2),\\
 &Y_{\mathrm{o}}^N(g(-z_2)Y_C(a,u^7)b,z_2).
\end{aligned}
\]
The preceding identity identifies the second line with the iterate in the original weak associativity identity.
The substitution $w_2=z_2^7,\ w_0=u^7$ is injective on the corresponding rings of iterated Laurent series. For every integer $m$, the expansions of $(z_2+u)^{7m}$ and $(z_2^7+u^7)^m$ agree, whether taken in nonnegative powers of $u$ or of $z_2$. For negative powers this follows by inverting the respective formal series. Thus the factor $(z_2+u)^{7r}$ and both expansions in the original weak associativity identity are obtained by substitution from the corresponding expressions in the new variables. For locality, use the common factor $(z_1-z_2)^{7r}=(w_1-w_2)^r$. In the reverse direction we use
\[
 Y_C\bigl(g(z_2+u)a,u^7\bigr)g(z_2)b
 =g(z_2)Y_{\mathrm{o}}(a,u)b ;
\]
The same substitutions establish weak associativity and locality in the original variables for the finitely many vector coefficients. Both constructions preserve the vacuum property and lower truncation, and $g(-z)g(z)=1$ shows that they are inverse to each other. Each mode on either side is a finite linear combination of modes on the other side, so the invariant subspaces coincide.

Suppose now that $N$ has an integer grading compatible with the original action. A homogeneous vector of degree $s$ in the new presentation and index shift $d$ has original degree $7s+d$. The coefficient of $z^j$ in $g(-z)a$ has original degree $7s+d+j$. Extracting the term with exponent $-7(m+s)$ in $Y_C^N(a,z^7)$ therefore gives the original mode with index $7(m+s)+j-1$. Thus every term changes the degree by $-7m+d$. Taking $s=1$ gives the formula for the affine modes.
\end{proof}

Regard $C$ as a module for itself and consider the spaces of finite Laurent polynomial combinations of the two kinds of vertex operators:
\[
 \mathscr P_C=\left\{\sum\limits_i w^iY_C(a_i,w)\right\},\qquad
 \mathscr P'=\left\{\sum\limits_i w^iY'(b_i,w)\right\},
\]
Here $a_i,b_i$ are vectors in the common space and only finitely many terms are nonzero. Both spaces contain all scalar Laurent polynomial multiples of the identity operator. By the Taylor formula in Lemma~\ref{lem:mix}, they are also closed under the $n$th product of formal series for every integer $n$.

\begin{lemma}\label{lem:laurent}
On the common vector space of the two vertex algebras, each acting on itself, we have $\mathscr P_C=\mathscr P'$. Consequently, the categories of weak modules for $C$ and for the vertex algebra from the lattice construction are equivalent. The equivalence preserves the underlying vector spaces, and the subspaces invariant under all modes coincide.
\end{lemma}
\begin{proof}
The lattice formulas show that the vertex operators associated with the affine generators of $C$ belong to $\mathscr P'$. Since the corresponding vectors generate $C$, we have $\mathscr P_C\subseteq\mathscr P'$.

For the reverse inclusion, the vertex operators of $S_2,S_3$ belong to $\mathscr P_C$, since these vectors are polynomials in the $A_2$ Cartan modes $\lambda_i(-j)$ with $j\leq3$ and denominators $2,3,6$. By closure under the $n$th product, the two coefficients in the identities following \eqref{eq:wick} belong to $\mathscr P_C$. Solving the first identity for $T$ and then the second for $W$, we obtain $T,W\in\mathscr P_C$. For $u,a\in C$ and $m\in\mathbb Z$, the commutator formula gives
\[
 [u_m,Y_C(a,w)]=\sum\limits_{j\geq0}\binom mj w^{m-j}Y_C(u_j a,w),
\]
where the sum is finite since $u_j a=0$ for sufficiently large $j$. Each of $T_0,W_0$ is a finite linear combination of modes of vectors in $C$.
Thus the adjoint actions of $T_0,W_0$ preserve $\mathscr P_C$.

Write $J_{rs}(t)=:\xi_r^+(t)\xi_s^-(t):$. Work in the auxiliary space with six pairs of Clifford generators. For $r\ne s$, the operator $J_{rs}$ is a nonzero scalar multiple of the vertex operator associated with the root vector $\epsilon_r-\epsilon_s$. For $r=s$, it is the Heisenberg vertex operator associated with $\epsilon_r$. The individual diagonal operators act in the auxiliary space, and their linear combinations of trace zero give the diagonal operators for $A_5$. The first identification follows from the leading coefficient in a product of lattice exponential vectors, and the second from the coefficient of order one in the regular part of a product for opposite lattice vectors. By \eqref{eq:splitab} and $\partial_w w^7=0$, we have
\begin{align*}
 T(w)&=-\sum\limits_{r,s=1}^6 s\,w^{5-r+s}J_{rs}(w^7),\\
 W(w)&=-\sum\limits_{r,s=1}^6 s(r+s)\,w^{4-r+s}J_{rs}(w^7).
\end{align*}
Only the terms with $r=s$ contribute to the coefficients of $w^{-2}$ and $w^{-3}$, respectively. Hence $T_0=H_T(0)$ and $W_0=H_W(0)$, where
$H_T=-\sum\limits_{r=1}^{6}r\epsilon_r$ and $H_W=-2\sum\limits_{r=1}^{6}r^2\epsilon_r$. The coordinates of each vector sum to zero in $k$, so these two zero modes are unchanged on removing the diagonal lattice factor. For a lattice vector $\alpha=(\alpha_2,\alpha_5)$, the lattice formulas give the simultaneous eigenvalues $(B_5(H_T,\alpha_5),B_5(H_W,\alpha_5))$ of the two adjoint actions on $Y'(e^\alpha,w)$. In particular, the eigenvalues for the component $J_{rs}$ associated with $\epsilon_r-\epsilon_s$ are $(s-r,2(s^2-r^2))$. For a component $\pm(\lambda_i,\nu_{rs})$ corresponding to a short root, with the sign fixed, they are $\mp(r+s,2(r^2+s^2))$.

For $\lambda,\mu\in k$, take the polynomial
\[
 \bigl(1-(\operatorname{ad}T_0-\lambda\,\mathrm{Id})^6\bigr)
 \bigl(1-(\operatorname{ad}W_0-\mu\,\mathrm{Id})^6\bigr).
\]
Since $k=\mathbb F_7$, this polynomial acts as $1$ on the simultaneous eigenvectors with the specified eigenvalues and as $0$ on the others. For an off-diagonal component, the first eigenvalue is nonzero. The ratio of the second eigenvalue to the first determines $r+s$, and the first then determines the ordered pair. For a component for a short root with fixed sign, the eigenvalues give $r+s$ and $r^2+s^2$; the identity $2rs=(r+s)^2-(r^2+s^2)$ then determines the unordered pair. Applied to $T(w)$ and $X_i^\pm(w)$, these polynomials extract the corresponding exponential vertex operators, each with a nonzero Laurent monomial factor. Removing those factors gives the vertex operators associated with all roots of $A_5$ and all the exponential vertex operators in \eqref{eq:short+} and \eqref{eq:short-}. The vertex operators associated with the roots of $A_2$ are already among those for the affine generators.

Let $D_0=\{a\in\mathcal M_L:Y'(a,w)\in\mathscr P_C\}$. This linear subspace is closed under the $n$th product for every $n\in\mathbb Z$. For the exponential vectors already obtained, take the leading coefficient in
\[
 Y'(e^\alpha,u)e^\beta
 =\varepsilon(\alpha,\beta)u^{B'(\alpha,\beta)}
   \bigl(e^{\alpha+\beta}+\text{terms of positive degree}\bigr)
\]
Since the roots of $A_2\oplus A_5$ and the lattice vectors $\pm(\lambda_i,\nu_{rs})$ generate $L$, this gives $e^\gamma\in D_0$ for every lattice vector.

For each basis vector $h$ of the root lattice $A_i$, the generators of the Heisenberg factor are given by $S_{h,n}=[t^n]E_i^-(h,t)$.
The substitution exponents $\kappa$ for the $A_2$ and $A_5$ factors are $1$ and $7$, respectively. Let $b$ be homogeneous in both Heisenberg factors, and let $d_b$ be the sum of its two degrees. Write
\[
 E_i^+(h,t)b=\sum\limits_{j\geq0}b_jt^{-j},
\]
where $b_0=b$ and $b_j$ has Heisenberg degree $d_b-j$. This expansion follows by applying the contraction factor $(1-x/t)^{(h,h')}$ to the generating series for the integral form. The terms with $j>d_b$ vanish. We proceed by induction on $d_b$ to show that $S_{h,n}be^\gamma\in D_0$ for all $h,n,\gamma$. If $d_b=0$, we already know that $be^{\gamma-h}$ belongs to $D_0$. Otherwise, write $b$ as a linear combination of products of the generators $S_{h',m}$ of positive degree. Removing one factor from each product and applying the induction hypothesis again gives $be^{\gamma-h}\in D_0$.

Take the coefficient of $u^{B'(h,\gamma-h)+\kappa n}$ in $Y'(e^h,u)(be^{\gamma-h})$ and divide by the nonzero cocycle factor. This gives
\[
 \sum\limits_{j\geq0}S_{h,n+j}b_j e^\gamma\in D_0 .
\]
For $j>0$, each term belongs to $D_0$ by induction on $d_b-j$. Subtracting those terms leaves the required vector at $j=0$. With $\kappa=7$, this induction also covers all generators of the integral form of the second Heisenberg factor. Therefore $D_0=\mathcal M_L$, and $\mathscr P'\subseteq\mathscr P_C$.

Let $N$ be a weak $C$-module. If $\sum\limits_i w^iY_C(a_i,w)$ acts as zero on the vacuum module, apply it to $\one$ and then apply the inverse of the corresponding translation series. This gives $\sum\limits_iw^ia_i=0$. Hence sending the sum to $\sum\limits_i w^iY_C^N(a_i,w)$ defines a linear map on $\mathscr P_C$. Lemma~\ref{lem:mix} gives the same conclusion for $Y'$.

On $N$, a common locality exponent for the finitely many pairs of vertex operators in two Laurent polynomial combinations also serves for the combinations themselves. By the module Jacobi identity and the product formula in Lemma~\ref{lem:mix}, the linear map preserves the $n$th product for every $n\in\mathbb Z$. Write $A(w),B(w)$ for the module operators corresponding to $Y'(a,w),Y'(b,w)$. Choose a common locality exponent $K$ for the actions on the vertex algebra itself and on $N$. For $m,n\in\mathbb Z$, put $d=\max(0,K-n)$. In the Laurent polynomial ring we have
\[
 w_1^m=\sum\limits_{j=0}^{d-1}\binom mjw_2^{m-j}(w_1-w_2)^j
           +(w_1-w_2)^dR_m(w_1,w_2).
\]
If $d=0$, the sum on the right is empty. If $d>0$, then $w_1/w_2$ is $1$ plus a nilpotent element modulo $(w_1-w_2)^d$, so the finite expansion also holds for $m<0$. In the difference of the residues of the two expansions, the remainder contains the factor
$R_m(w_1,w_2)(w_1-w_2)^{n+d}[A(w_1),B(w_2)]$, which vanishes since $n+d\geq K$. Let $\iota_{12},\iota_{21}$ denote the expansions in nonnegative powers of $w_2/w_1$ and $w_1/w_2$, respectively. We obtain
\begin{align*}
 &\Res_{w_1}\,w_1^m\bigl(\iota_{12}(w_1-w_2)^n A(w_1)B(w_2)
                -\iota_{21}(w_1-w_2)^n B(w_2)A(w_1)\bigr)\\
 &\qquad=\sum\limits_{j\ge0}\binom mj\,w_2^{m-j} Y'^N(a_{(n+j)}'b,w_2).
\end{align*}
The right-hand side follows from preservation of the $(n+j)$th products; terms with $n+j\geq K$ vanish. Multiplication by an arbitrary integer power $w_2^\ell$ followed by taking the residue gives every coefficient of the module Jacobi identity. The finite Laurent polynomial representations preserve the identity operator and lower truncation. The reverse construction is identical, and the two constructions are inverse to each other. Each mode on either side is a finite linear combination of modes on the other side, so the invariant subspaces coincide.
\end{proof}

\subsection{Translation by lattice vectors and induction from degree zero}\label{sec:shift}

\subsubsection{The action of translation by lattice vectors on the formal series}

Let $\rho=(-3,2,1)$ record the degrees of the three natural weights $\lambda_i$ of $A_2$ in the principal grading, and put
$\ell_r=\frac72-r$ for $1\leq r\leq6$. Under the isomorphisms in Subsection~\ref{sec:desc}, the vacuum module and the module of highest weight $4$ correspond to the lattice $L$ and the coset $L+\eta_0$, respectively. Set
\[
 \eta_*=(\lambda_1,-\pi_6(\epsilon_1)).
\]
Its class in the two discriminant groups is $(1,-1)$, so it represents the same lattice coset as the earlier choice of $\eta_0$. The vector corresponds to the original highest weight vector $e_0$. Its degree in the principal grading of $A_2$ is $-3$, and its $A_5$ component gives a vector of lowest degree in the coset indexed by $-1$. Thus $e^{\eta_*}$ has degree $0$ in the original relative grading. The pairing of the lattice vector with $L$ under $B'$ is integral.

\begin{lemma}\label{lem:shift}
For each $\zeta\in L+\eta_*$, translation by $\zeta$ defines an automorphism $\sigma_\zeta$ of $\mathscr P'$ over the Laurent polynomial ring, preserving the $n$th product for every $n\in\mathbb Z$. If $\Gamma_\alpha(w)=Y'(e^\alpha,w)$, then
\begin{equation}\label{eq:sigmadef}
 \sigma_\zeta(\Gamma_\alpha(w))
 =w^{B'(\alpha,\zeta)}\Gamma_\alpha(w).
\end{equation}
For the Heisenberg generators $h(-1)\one$ of the first and second lattices, the corresponding vertex operators acquire additive terms given by the respective pairings multiplied by $w^{-1}$ and $w^{-7}$. The inverse is $\sigma_{-\zeta}$. The pullback of the action on the module for the lattice coset $L+\eta_*$ along $\sigma_{-\eta_*}$ gives the vacuum module, with $e^{\eta_*}$ corresponding to the vacuum vector.
\end{lemma}
\begin{proof}
With $\eta_0$ as in the construction of the lattice module, set $\delta=\zeta-\eta_0\in L$. For each vector $b$ in the Heisenberg factor and each $\mu\in L$, define
\[
 S_\zeta(b e^\mu)=\varepsilon(\mu,\delta)b e^{\zeta+\mu}.
\]
The cocycle identity
\[
 \varepsilon(\mu,\delta)\varepsilon(\alpha,\mu+\delta)
 =\varepsilon(\alpha,\mu)\varepsilon(\alpha+\mu,\delta)
\]
shows that conjugation by $S_\zeta$ from the coset module to the vacuum module preserves the cocycle factors of the exponential vertex operators. The Heisenberg modes with nonzero indices act as before, while the lattice power acquires the factor $w^{B'(\alpha,\zeta)}$, giving \eqref{eq:sigmadef}. The Heisenberg zero modes for the two lattices are shifted by their respective pairings with $\zeta$. The vertex operators of general vectors in the integral forms of the Heisenberg factors are determined by the $n$th products for $n\in\mathbb Z$. By the induction on Heisenberg degree in the proof of Lemma~\ref{lem:laurent}, the exponential vertex operators generate $\mathscr P'$ under multiplication by Laurent monomials and the $n$th products for $n\in\mathbb Z$. Conjugation preserves both operations and hence maps $\mathscr P'$ into itself. The same construction with $-\zeta$ gives the inverse on the generators. Here $2\eta_0\in L$, so $-\zeta$ belongs to the same coset. When $\zeta=\eta_*$, composing with the inverse gives the vacuum action, and $S_{\eta_*}\one=e^{\eta_*}$.
\end{proof}

By Lemmas~\ref{lem:laurent} and~\ref{lem:shift}, on any weak module for the original Virasoro vertex algebra we may transport the action to the lattice vertex operators and then pull it back along $\sigma_{-\eta_*}$ to obtain an action of the affine modes. We call this pullback the twist. We now use the original integer grading to bound the degrees of vectors obtained by applying the twisted affine modes to lifts.

\subsubsection{The original integer grading and the characters of the lattice modules}

We show that the affine module isomorphisms in Subsection~\ref{sec:desc} preserve the original integer grading.

Let $a=(a_2,a_5)$ be a lattice vector and let $b$ be homogeneous in both Heisenberg factors, with degrees $b_2,b_5$, respectively. For $a\in L$ or $L+\eta_*$, define the rational degrees
\begin{align*}
 E(a)&=\frac72\|a_2\|^2+\frac{49}{2}\|a_5\|^2+(\rho,a_2)+7(\ell,a_5),\\
 \mathcal E(be^a)&=E(a)+7b_2+49b_5=7D(be^a)+(\rho,a_2).
\end{align*}
These degrees are computed in $\mathbb Q$.

\begin{lemma}\label{lem:strict-grading}
Under the isomorphisms in Subsection~\ref{sec:desc}, the spaces $V(j)$ and $M(j)$ in original relative degree $j$ correspond, respectively, to the subspaces of $\mathcal M_L$ with $\mathcal E=j$ and of $\mathcal M_{L+\eta_*}$ with $\mathcal E=\frac94+j$.
\end{lemma}
\begin{proof}
After the modes are rearranged in the Clifford vacuum module, the exterior algebra generator $e_{7q+i}$ has original Virasoro weight $7(q+\frac12)+(i-3)$. Let $X$ be a matrix of degree $d$ in the principal grading. The affine mode $J_X(m)$ changes the degree in the new presentation by $-m$ and the principal degree by $d$. Thus it changes the original integer degree by $d-7m$. The radicals of the pairings are homogeneous for both gradings, so the same relation holds on the quotients.

In the lattice modules, apply the coefficient of $w^j$ in $Y'(e^\alpha,w)$ to a vector in the summand indexed by $a$.
Compute separately the changes in the Heisenberg degree (counting the second factor with weight $7$), the quadratic term, and the linear term:
\[
 \begin{aligned}
 \Delta D
 &=\bigl(j-B'(\alpha,a)\bigr)
   +\bigl(B'(\alpha,a)+\tfrac12B'(\alpha,\alpha)\bigr)
   +(\ell,\alpha_5)\\
 &=j+\tfrac12B'(\alpha,\alpha)+(\ell,\alpha_5).
 \end{aligned}
\]
If the exponential term is multiplied by $w^b$, the mode of index $m$ is obtained by taking $j=-m-1-b$.
Substituting the explicit powers from \eqref{eq:short+} and \eqref{eq:short-} and the degrees of lattice vectors from Subsection~\ref{sec:desc}, we obtain
\[
 \begin{array}{c|cc}
  & b & \tfrac12B'(\alpha,\alpha)+(\ell,\alpha_5)\\ \hline
 \text{long root}&0&1\\
 \text{positive short root term}&11-r-s&12-r-s\\
 \text{negative short root term}&r+s-3&r+s-2
 \end{array}
\]
\[
 \Delta D=(-m-1-b)+(b+1)=-m .
\]
The Cartan modes are Heisenberg modes and also change $D$ by $-m$.
The three kinds of operators change $a_2$, giving
\[
 \Delta(\rho,a_2)=
 \begin{cases}
 \rho_i-\rho_j,&\alpha_2=\lambda_i-\lambda_j,\\
 \pm\rho_i,&\alpha_2=\pm\lambda_i,\\
 0,&\text{Cartan mode}.
 \end{cases}
\]
This value is $1$ on both simple roots, changes sign for the opposite root, and is additive under root addition. It is therefore the degree $d$ in the principal grading. Combining the two changes gives $\Delta\mathcal E=7\Delta D+\Delta(\rho,a_2)=d-7m$.

The vacuum vector has $\mathcal E$-degree $0$. In the $7$-dimensional top levels, $e_0$ corresponds to a nonzero multiple of $e^{\eta_*}$, since both lie in the one-dimensional weight space for $\lambda_1$. Normalize the isomorphism to identify the two vectors. The latter has $\mathcal E$-degree $7\cdot\frac34+\rho_1=\frac94$. Each module is spanned by products of homogeneous affine modes applied to the indicated vector. The isomorphisms intertwine the affine modes, and each mode has the same degree shift on both sides. Thus the isomorphisms and their inverses preserve the relative gradings.
\end{proof}

Let $\operatorname{ch}_N(t)=\sum\limits_{j\geq0}\dim_k N(j)\,t^j$ be the character of $N$ in the relative grading, with $t$ a formal variable. The integral forms of the two Heisenberg factors are polynomial algebras on, respectively, $2$ and $5$ complete symmetric functions in each positive degree. Their generators of usual degree $m$ have degrees $7m$ and $49m$, respectively, in the $\mathcal E$ grading. By Lemma~\ref{lem:strict-grading}, the characters of $V,M$ are, respectively,
\begin{equation}\label{eq:characters}
 \frac{\sum\limits_{a\in L} t^{E(a)}}{\prod\limits_{m\ge1}(1-t^{7m})^2(1-t^{49m})^5},
 \qquad
 \frac{\sum\limits_{a\in L+\eta_*} t^{E(a)-\frac94}}{\prod\limits_{m\ge1}(1-t^{7m})^2(1-t^{49m})^5}.
\end{equation}

\subsubsection{Admissible modules induced from one-dimensional Zhu algebra modules}

For $h=0,4$, let $U_0(h)$ be the admissible $V$-module induced from the one-dimensional $A(V)$-module on which $x$ acts as $h$. We use Griffin's induction construction \citep{Griffin}, with the top level placed in relative degree zero. The induced module is generated by its top level, and its degree-zero subspace is isomorphic to the given $A(V)$-module. Its universal property is as follows: for any admissible $V$-module $N$, every $A(V)$-module homomorphism from the given one-dimensional $A(V)$-module to $N(0)$ extends uniquely to a graded $V$-module homomorphism from $U_0(h)$ to $N$. Since $V$ is strongly generated by $\omega$, products of negative Virasoro modes applied to the top level span $U_0(h)$. Let $\pi:U_0(4)\to M$ be the surjective homomorphism induced by the identity on the top level, and set $K=\ker\pi$. Choose a highest weight vector $v$ with $\pi(v)=e^{\eta_*}$.

\begin{lemma}\label{lem:low-inj}
We have $K(j)=0$ for $0\leq j\leq3$.
\end{lemma}
\begin{proof}
Set $q=(L(-2)^2-2L(-4))\one$. Since $q=0$ in $V$, all its modes act as zero on $U_0(4)$. Write $Y(q,z)=\sum\limits_m Q_m z^{-m-4}$. The formula for the normally ordered product and the second Hasse derivative give
\[
 Q_m=\sum\limits_{i\leq-2} L(i)L(m-i)+
       \sum\limits_{i\geq-1} L(m-i)L(i)-(m+2)(m+3)L(m).
\]
Using $L(0)v=4v$ and $L(i)v=0$ for $i>0$, we obtain
\[
 0=Q_{-2}v=L(-1)^2v+8L(-2)v,\qquad
 0=Q_{-3}v=2L(-2)L(-1)v+8L(-3)v .
\]
The relation $[L(-1),L(-2)]=L(-3)$ then expresses $L(-1)^3v$ as a scalar multiple of $L(-3)v$. By the PBW theorem, each of the subspaces of relative degrees $0,1,2,3$ has dimension at most $1$. In $M$, on the other hand,
\[
 L(1)^jL(-1)^j\pi(v)=(j!)^2\pi(v)\ne0
 \qquad(0\leq j\leq3),
\]
since $2\cdot4=1$ in $k$. Thus $\pi$ is an isomorphism in these degrees.
\end{proof}

The next lemma uses the uniqueness of the Laurent expression to show that the degree shifts on the adjoint module hold on every module admissible for the original grading.

\begin{lemma}\label{lem:laurent-degree}
Let $F(w)\in\mathscr P_C$ and fix an integer $c_0$. Suppose that on $C$, regarded as a module for itself and endowed with the grading transported from $V$, the coefficient $[w^{j_0}]F(w)$ shifts the original degree by $7j_0+c_0$ for every integer $j_0$. Then the same holds on any module admissible for the original grading.
\end{lemma}
\begin{proof}
Write $F(w)=\sum\limits_iw^iY_C(a_i,w)$ and let $a_{i,h}$ be the component of $a_i$ of original integer degree $h$. By the coefficient formula in Lemma~\ref{lem:weak-old}, $[w^{j_0}]w^iY_C(a_{i,h},w)$ shifts the degree by $h+7(j_0-i)$ on any module admissible for the original grading. Group the summands of the Laurent expression by $h-7i$. Since the integer grading of the adjoint module is a direct sum, for each $j_0$ the coefficients of all groups except the one indexed by $c_0$ vanish on the adjoint module. Apply each of these Laurent sums to the vacuum vector and compare coefficients as in the proof of Lemma~\ref{lem:laurent}. It follows that these sums vanish on every corresponding weak module, leaving only the group indexed by $c_0$.
\end{proof}

\begin{lemma}\label{lem:cartan-degree}
The $A_5$ Cartan zero modes given by Lemmas~\ref{lem:weak-old} and~\ref{lem:laurent} preserve the original integer grading on every module admissible for that grading. For $h\in k\otimes_\mathbb Z A_5$, the commutator of its zero mode with $\Gamma_\alpha(w)$ is $B_5(h,\alpha)\Gamma_\alpha(w)$ on every corresponding weak module.
\end{lemma}
\begin{proof}
On the adjoint module, the mixed lattice vertex operator $Y'(h,w)$ has coefficients only at powers $w^{-7m-7}$. The translation series on the second factor uses the variable $w^7$, so $D^{(1)}h=0$. Thus the formal derivative of $Y'(h,w)$ vanishes on every corresponding weak module, and every nonzero term has exponent divisible by $7$. On the adjoint module the coefficient of this power is the usual mode $h(m)$ for the second lattice. It shifts the degree in the second Heisenberg factor by $-m$ and preserves both lattice indices. By Lemma~\ref{lem:strict-grading}, it shifts the original degree by $-49m=7(-7m-7)+49$. Applying Lemma~\ref{lem:laurent-degree} with $F(w)=Y'(h,w)$ and $c_0=49$, we conclude that $[w^{-7}]Y'(h,w)$ preserves the original degree on every module admissible for that grading. This coefficient is $h(0)$.

Let $h_j$ denote the mode of index $j$ of $Y'(h,w)$ with respect to the ordinary integer powers. On $e^\alpha$, the lattice formulas give $h_j e^\alpha=0$ for $0\leq j<6$ and $h_6e^\alpha=B_5(h,\alpha)e^\alpha$. Substitution in the mode commutator formula
\[
 [h_6,Y'(e^\alpha,w)]
   =\sum\limits_{j=0}^{6}\binom6j w^{6-j}Y'(h_je^\alpha,w)
\]
gives the asserted identity. The formula uses only the Jacobi identity for modules over the mixed lattice vertex algebra and hence holds on every corresponding weak module.
\end{proof}

\begin{proposition}\label{prop:bound}
The induced map $\pi:U_0(4)\to M$ is an isomorphism.
\end{proposition}
\begin{proof}
Precompose the weak module actions on both sides with $\sigma_{-\eta_*}$. The quotient becomes the vacuum module, and $\pi(v)$ becomes the vacuum vector. Write $J^\sigma(m)$ for the twisted affine modes. If a component of the vertex operator of an affine generator has lattice vector $\alpha$ and principal degree $d$, then its twisted mode of index $m$ shifts the original degree by
\begin{equation}\label{eq:twistdegree}
 d-7m+7B'(\alpha,\eta_*).
\end{equation}
Indeed, the twist multiplies the component by $w^{-B'(\alpha,\eta_*)}$, so the twisted mode is the mode of index $m-B'(\alpha,\eta_*)$ of the original vertex operator. The simultaneous Cartan projections in Lemma~\ref{lem:laurent} show that each exponential component, with its Laurent monomial factor removed, belongs to $\mathscr P_C$. Multiplication by the monomial gives another element of $\mathscr P_C$. In the lattice realization, the untwisted mode of index $m$ of every exponential component shifts the degree by $d-7m$, as in the proof of Lemma~\ref{lem:strict-grading}. Applying Lemma~\ref{lem:laurent-degree} with $j_0=-m-1$ and $c_0=d+7$ gives the same shift for each component on every module admissible for the original grading.

For an $A_2$ long root $\lambda_i-\lambda_j$, the shift in \eqref{eq:twistdegree} at $m=0$ is $(\rho_i+7\delta_{i1})-(\rho_j+7\delta_{j1})$, which is at most $3$. When $m>0$, the shift is negative. Twisting the vertex operator of an $A_2$ Cartan element adds only a constant multiple of $w^{-1}$. Its zero mode therefore preserves the original degree, and its positive modes lower it. These nonnegative modes annihilate the vacuum, so their values on $v$ lie in $K$ and vanish by Lemma~\ref{lem:low-inj}.

For the action obtained by pullback along $\sigma_{-\eta_*}$, consider the zero mode of $X_3^+(w)$, the vertex operator for the short root of principal degree $\rho_3=1$. For $\alpha=(\lambda_3,\nu_{rs})$, the pairing in the first lattice is $-\frac13$ and that in the second lattice is $\frac13-\mathbf1_{\{1\in\{r,s\}\}}$, where $\mathbf1$ denotes the indicator of the stated condition. Thus the contribution of the component indexed by $\alpha$ to this zero mode shifts the original degree by
\[
 1+7B'(\alpha,\eta_*)
 =1+7\bigl(2-7\mathbf1_{\{1\in\{r,s\}\}}\bigr)
 =\begin{cases}
 15,&1\notin\{r,s\},\\
 -34,&1\in\{r,s\}.
 \end{cases}
\]
Each component involving the index $1$ shifts the degree by $-34$ and hence annihilates the degree-zero vector $v$. For a pair $r,s\ne1$, denote the action of the corresponding component on $v$ by $y_{rs}\in U_0(4)(15)$. Then
\[
 X_3^{+,\sigma}(0)v=\sum\limits_{\substack{r<s\\r,s\ne1}}y_{rs}\in K(15).
\]
Set $b_{rs}=-\epsilon_1+\epsilon_r+\epsilon_s$. For $H=\epsilon_i-\epsilon_j$,
Lemma~\ref{lem:cartan-degree} shows that $H(0)$ preserves the one-dimensional subspace $U_0(4)(0)$.
Since $\pi$ commutes with $H(0)$, the vectors $v$ and $\pi(v)$ have the same Cartan weight $-\pi_6(\epsilon_1)$.
The commutator formula in the same lemma then gives
\[
 H(0)y_{rs}=\bigl((b_{rs})_i-(b_{rs})_j\bigr)y_{rs}\quad\text{in }k .
\]
If two unordered pairs have the same Cartan weight, set $c=b_{rs}-b_{r's'}$. Then
\[
 c_i-c_j\equiv0\pmod7\quad\text{for all }i,j,\qquad
 c_i\in\{-1,0,1\},\qquad \sum\limits_i c_i=0.
\]
Hence all $c_i$ are equal as integers. Their sum is zero, so $c=0$ and the two unordered pairs coincide.
Since $K(15)$ is stable under these Cartan zero modes, projecting $\sum y_{rs}$ onto the common eigenspaces gives
$y_{rs}\in K(15)$.

Suppose that some $y=y_{rs}$ is nonzero. Take a maximal proper graded submodule of the graded $V$-submodule generated by $y$ and denote the quotient by $S$. Such a maximal submodule exists: no proper submodule contains the generating vector, so the union of a chain of proper graded submodules is still proper. Thus $S$ is simple as a graded module and the image of $y$ in $S$ is nonzero. Let $j$ be the lowest original degree of $S$. Since $K(0)=0$, we have $j\geq1$. With $S(j)$ placed in relative degree zero, we have $S(j)\subseteq\Omega_0(S)$. Since $A(V)\cong k[x]/(x(x-4))$, there is a nonzero $L(0)$-eigenvector $w$ in $S(j)$ of eigenvalue $0$ or $4$. The positive Virasoro modes annihilate $w$, and $L(0)$ acts on it by a scalar. Graded simplicity and the PBW theorem show that products of negative Virasoro modes applied to $w$ span $S$. In particular, $S(j)=kw$. The Virasoro Verma module of this highest weight has a unique quotient that is simple as a graded module. With this relative grading, $S$ is therefore isomorphic to $V$ or $M$. By construction of the weak module action, the quotient map and this isomorphism both intertwine the untwisted Cartan zero modes. The image of the generating vector in $S$ has relative degree at most $14$.

Identify $S$ with $\mathcal M_L$ or $\mathcal M_{L+\eta_*}$ using the isomorphisms over $k$, and expand the nonzero image of $y$ in the lattice basis. By Lemma~\ref{lem:strict-grading} and the diagonal action of the Cartan zero modes, every basis vector appearing with nonzero coefficient has the same degree and Cartan weight as the image of $y$. Choose one such vector in the summand indexed by $a=(a_2,a_5)$. Since the relative degree is at most $14$ and both Heisenberg degrees are nonnegative, $E(a)\leq14+\frac94$. Completing the square gives
\[
 \frac72\left\|a_2+\frac{\rho}{7}\right\|^2
 +\frac{49}{2}\left\|a_5+\frac{\ell}{7}\right\|^2
 =E(a)+\frac{39}{4}\leq26,
 \qquad
 \left\|a_5+\frac{\ell}{7}\right\|\leq\frac{\sqrt{52}}{7}.
\]
Choose $b\in\mathbb Z^6$ with $a_5=\pi_6(b)$. Since $\pi_6$ changes all coordinates by the same amount, for any $i\ne j$ we have
\begin{align*}
 |b_i-b_j|
 &=|(a_5,\epsilon_i-\epsilon_j)|\\
 &\leq \sqrt{2}\left\|a_5+\frac{\ell}{7}\right\|
          +\frac{|\ell_i-\ell_j|}{7}\\
 &\leq \frac{\sqrt{104}+5}{7}<3.
\end{align*}
Thus $|b_i-b_j|\leq2$. Set $b_*=-\epsilon_1+\epsilon_r+\epsilon_s$. Comparing eigenvalues of the Cartan zero mode for $\epsilon_i-\epsilon_j$ gives
\[
 b_i-b_j\equiv(b_*)_i-(b_*)_j\pmod7.
\]
The integers on both sides lie in $[-2,2]$ and hence are equal. All coordinates of $b-b_*$ are therefore equal, so $a_5=\pi_6(b_*)$.

In this case $\|a_5\|^2=3-\frac16$ and $(\ell,a_5)=\frac92-r-s\geq-\frac{13}{2}$, so the $A_5$ contribution to $E(a)$ is at least
\[
 \frac{49}{2}\left(3-\frac16\right)-7\cdot\frac{13}{2}
 =\frac{287}{12}.
\]
Completing the square shows that the $A_2$ contribution to $E(a)$ is at least $-1$. Hence $E(a)\geq\frac{287}{12}-1>14+\frac94$, a contradiction. Thus all $y_{rs}$ vanish.

In the finite-dimensional Lie algebra $\mathfrak g$, the long roots and Cartan elements of $A_2$, together with $X_3^+$, generate all zero modes. The action of $A_2$ gives the three $X_i^+$, and brackets of two vectors associated with short roots of the same sign then give the $X_i^-$. Thus $\mathfrak g(0)$ annihilates $v$. The mode of index one of any nonzero $A_2$ Cartan element also annihilates $v$. Since $\mathfrak g$ is simple, applying the adjoint action to any such mode generates all modes of index one. The brackets of $\mathfrak g(1)$ with $\mathfrak g(m)$ generate $\mathfrak g(m+1)$ for $m\geq1$. Hence all nonnegative affine modes annihilate $v$.

We therefore obtain a map from the universal affine vacuum module to the submodule generated by $v$. The map intertwines the vertex operators of all affine generators, so it is a homomorphism of modules for the universal affine vertex algebra. The action on the target already factors through the quotient $C$ of the universal affine vertex algebra. A vector $r$ in the maximal graded ideal of the universal affine vacuum module maps to $r_{-1}v=0$, so the map factors through $C$ as well. Let $s^\sigma$ denote the resulting homomorphism from $C$ and $\pi^\sigma$ the twisted quotient map to $C$. Since $\pi^\sigma s^\sigma$ fixes the vacuum vector and the vacuum generates $C$, we have $\pi^\sigma\circ s^\sigma=\operatorname{Id}_C$. On reversing the twist, the resulting section of $\pi$ has image containing the highest weight vector $v$ and hence has image $U_0(4)$. This proves that $\pi$ is an isomorphism.
\end{proof}

\subsection{Rationality and decomposition of the higher Zhu algebras}\label{sec:an}

\begin{lemma}\label{lem:vir-mobius-seven}
The positive and negative divided powers on the Virasoro vacuum module, as well as the Cartan binomial operators, preserve the radical of the reduced vacuum contravariant form.
The resulting operators give $V$ a Möbius structure compatible with the integer grading.
\end{lemma}
\begin{proof}
We follow the divided power conventions of Li and Mu \citep{LiMuForms} and Griffin \citep{Griffin}. The Virasoro modes satisfy $[L(1),L(-1)]=2L(0)$. In these conventions the Cartan element is $H=-2L(0)$. On the subspace of integer weight $s$, its $r$th binomial operator acts as $\binom{-2s}{r}$. Thus $[L(1),L(-1)]=-H$, and $H$ acts as $-2s$.

For each $r\ge0$, define the operator on the PBW basis of the universal Virasoro vacuum module over $\mathbb Z_{(7)}$ as follows:
\[
 L(1)^{(r)}\bigl(L(-m_1)\cdots L(-m_l)\one\bigr)
 =
 \sum\limits_{r_1+\cdots+r_l=r}
 \left(\prod\limits_{i=1}^{l}\binom{m_i+1}{r_i}\right)
 L(-m_1+r_1)\cdots L(-m_l+r_l)\one ,
\]
Here $m_i\ge2$, the sum is over $r_i\ge0$, and $L(1)^{(r)}\one=\delta_{r,0}\one$.
Since $c=\frac12$ and $12$ is invertible in $\mathbb Z_{(7)}$, the Virasoro commutation relations have coefficients in $\mathbb Z_{(7)}$. These relations allow us to express the right-hand side in the vacuum PBW basis over this ring before reducing the coefficients to $k$. The same relations show that the vacuum contravariant form takes values in $\mathbb Z_{(7)}$.
The formula applies in particular when $r\ge7$. Over the rationals the operator is $L(1)^r/r!$, by the identity
$(\operatorname{ad}L(1))^jL(-m)=j!\binom{m+1}{j}L(-m+j)$.
Over $k$ the operator is defined by reducing the integral PBW formula above. Similarly, $D^{(r)}$ is
$L(-1)^r/r!$ over the rationals. To obtain its PBW formula, replace the coefficient and mode in each factor by
$\binom{m_i+r_i-2}{r_i}$ and $L(-m_i-r_i)$.

Set $E_+(u)=\sum\limits_{r\geq0} u^r L(1)^{(r)}$, where $L(1)^{(r)}$ lowers the integer weight by $r$. We use the following covariance identity:
\[
 E_+(u)Y(a,z)E_+(-u)=
 Y\left(E_+\bigl(u(1-uz)\bigr)(1-uz)^{-2L(0)}a,\,
           \frac{z}{1-uz}\right).
\]
On the subspace of integer weight $s$, the expression $(1-uz)^{-2L(0)}$ denotes the binomial power series $(1-uz)^{-2s}$.

On the integral lattice, the two families of operators are adjoint with respect to the vacuum contravariant form defined by $L(m)^*=L(-m)$.
Both $(L(1)^{(r)}a,b)=(a,D^{(r)}b)$ and the identity obtained by interchanging the two operators remain valid after reduction.
For $a$ in the radical and any $b$, we have $(L(1)^{(r)}a,b)=(a,D^{(r)}b)=0$. Interchanging the two operators gives $(D^{(r)}a,b)=0$, so both families preserve the radical. The Cartan binomial operators act by scalars on the integer weight spaces and preserve the graded radical as well.
The operators therefore descend to $V$. The vacuum PBW integral form is free, so it embeds in its extension to the rationals. The Virasoro modes preserve the integral form by the commutation relations, and
$Y(L(-m)a,z)=:\partial_z^{(m-2)}Y(\omega,z)Y(a,z):$ for $m\ge2$
shows by induction on PBW length that all vertex operator modes preserve it. Thus every coefficient in the divided power relations and in the covariance identity preserves the integral form. The identities thus hold on the integral form and continue to hold after reduction to $V$.
\end{proof}

\begin{theorem}\label{thm:rational}
The vertex operator algebra $V=L(\frac12,0)_k$ is rational. Up to isomorphism, it has exactly two irreducible admissible modules: the vacuum module $V$ and the module $M=L(\frac12,4)_k$ of highest weight $4$. Each has a one-dimensional top level, placed in relative degree zero. For every $n\geq0$, the higher Zhu algebra $\widetilde A_n(V)$ decomposes as
\[
 \widetilde A_n(V)\cong
 \prod\limits_{\substack{0\le j\le n\\V(j)\ne0}}
 \operatorname{End}_k V(j)
 \ \times\
 \prod\limits_{\substack{0\le j\le n\\M(j)\ne0}}
 \operatorname{End}_k M(j).
\]
The graded characters of the two modules, given in \eqref{eq:characters}, determine the sizes of the matrix factors. For $0\leq n<7$, the same decomposition holds for $A_n(V)$. For $n\geq7$, the natural surjection $A_n(V)\to\widetilde A_n(V)$ has nonzero kernel.
\end{theorem}
\begin{proof}
By Proposition~\ref{prop:bound}, $U_0(4)\cong M$. We now show that the induced module $U_0(0)$ is irreducible. Let $v$ be its highest weight vector. If $L(-1)v$ were nonzero, it would be a Virasoro highest weight vector of weight $1$. The graded submodule it generates would then have a one-dimensional \(A(V)\)-module as its top level, with \(x\) acting as \(1\), contrary to \eqref{eq:quad}. Hence $L(-1)v=0$. Since $v$ has highest weight zero, we have $L(m)v=0$ for all $m\geq -1$. The universal property of the Virasoro vacuum module gives a Virasoro module homomorphism sending the vacuum to $v$. By the iterate formulas for the generator $\omega$, the homomorphism also intertwines the action of the universal Virasoro vacuum vertex algebra. If $r$ lies in the kernel of the map from that vertex algebra to $V$, then the homomorphism sends $r=r_{-1}\one$ to $r_{-1}v=0$, since the target is a $V$-module. It follows that the homomorphism induces a graded $V$-module homomorphism $V\to U_0(0)$. The map is surjective because $v$ generates $U_0(0)$ and injective because $V$ has no nonzero proper graded ideal.

The induced modules $U_0(0)$ and $U_0(4)$ are also irreducible as weak modules. In either module, let $x$ be a nonzero vector in a weak submodule and let $x_d$ be its nonzero component of highest degree $d$. Since the module is irreducible as a graded module, $x_d$ generates it. Taking the part of degree $-d$ of a linear combination of products of modes, we obtain an operator that sends $x_d$ to a nonzero vector in the one-dimensional top level. This operator annihilates all components of $x$ of degree less than $d$. The weak submodule therefore contains the top level and hence is the whole module.

Let $\mathscr U(V)$ denote the graded enveloping algebra of the modes, subject to the vacuum and module Jacobi relations. Each homogeneous component is completed with respect to the truncation conditions on its action in low degrees. For $r,s\geq0$, take the closed left ideal generated by all homogeneous elements of degree less than $-s$. Let $\mathsf Z_{r,s}(V)$ be the quotient of $\mathscr U(V)_{r-s}$ by the corresponding homogeneous component of this ideal. It is the Zhu bimodule for the action from degree $s$ to degree $r$. Griffin \citep{Griffin} identifies the diagonal term $\mathsf Z_{s,s}(V)$ with $\widetilde A_s(V)$ via $[a]\mapsto o(a)$. The generators of $\widetilde O_s(V)$ in \eqref{eq:zhu-defining-subspaces} are those used in this identification. The mode transition algebra in degree $j$ is
\[
 \mathfrak A_j(V)=
 \mathsf Z_{j,0}(V)\otimes_{\widetilde A_0(V)}\mathsf Z_{0,j}(V).
\]
The two factors act from degree $0$ to degree $j$ and from degree $j$ to degree $0$, respectively. In the construction of Griffin \citep{Griffin}, multiplication composes the middle two factors at degree $0$: $(a\otimes b)(c\otimes d)=a\otimes((bc)d)$, where $bc$ denotes the image of the product in $\widetilde A_0(V)$.

We use the following form of the criterion of Griffin \citep{Griffin}. Let $B$ be a Möbius vertex algebra over a field, and suppose that $\widetilde A_0(B)$ is a finite direct product of full matrix algebras over that field. Suppose that for every irreducible $\widetilde A_0(B)$-module $T$, the induced module $U_0(T)$ is an irreducible admissible module with finite-dimensional homogeneous subspaces. Then
\[
 \mathfrak A_j(B)\cong
 \prod\limits_{\substack{T\\U_0(T)(j)\ne0}}\operatorname{End} U_0(T)(j)
 \qquad(j\geq0),
\]
where $T$ runs over the isomorphism classes of irreducible $\widetilde A_0(B)$-modules. Each $\mathfrak A_j(B)$ has a strong identity element, which acts as an identity on mode transitions into or out of degree $j$. Under the multiplication map to $\widetilde A_j(B)$, the identity of $\mathfrak A_j(B)$ gives the central idempotent of the first factor in the decomposition
$\widetilde A_j(B)\cong\mathfrak A_j(B)\times\widetilde A_{j-1}(B)$ for $j\geq1$.

For rationality, the criterion also assumes that for every admissible $B$-module $W$ with nonzero $W(0)$, the subspace $W(n)$ is nonzero for all sufficiently large $n$. Under these conditions $B$ is rational: every admissible module is a direct sum of irreducible admissible modules, and each homogeneous subspace of an irreducible admissible module is finite-dimensional.

Apply the criterion with $B=V$. The Möbius structure is given by Lemma~\ref{lem:vir-mobius-seven}, and Corollary~\ref{cor:zhu-zero-explicit} gives $\widetilde A_0(V)=A(V)\cong k\times k$. The corresponding degree-zero induced modules $V,M$ are irreducible and have finite-dimensional homogeneous subspaces. Iterating the decomposition gives
\[
 \widetilde A_n(V)\cong
 \prod\limits_{\substack{0\le j\le n\\V(j)\ne0}}\operatorname{End}_{k}V(j)
 \ \times\
 \prod\limits_{\substack{0\le j\le n\\M(j)\ne0}}\operatorname{End}_{k}M(j).
\]
We next identify the isomorphism in this decomposition. Set $S_0=V,S_4=M$, and choose a basis vector $v_h$ of $S_h(0)$. Let $e_h\in A(V)$ be the idempotent acting as $1$ on $S_h(0)$ and as $0$ on the other top level. Choose any lift $\widehat e_h$ of this idempotent to degree zero in the enveloping algebra. For $P\in\mathscr U(V)_j$ and $Q\in\mathscr U(V)_{-j}$, we have
\[
 Qx=\lambda_Q(x)v_h,\qquad
 (P\widehat e_h Q)x=\lambda_Q(x)Pv_h\qquad (x\in S_h(j)).
\]
Since $v_h$ generates $S_h$, the vectors $Pv_h$ span $S_h(j)$. Likewise, any nonzero homogeneous vector $x\in S_h(j)$ generates the irreducible graded module. By taking the homogeneous part of degree $-j$ of a linear combination of mode products, we can send $x$ to a nonzero vector in the top level. Thus the functionals $\lambda_Q$ separate points of $S_h(j)$. Since the space is finite-dimensional, they span its dual. The operator $P\widehat e_h Q$ vanishes on the subspace of the same degree in the other irreducible module. It also vanishes on each subspace of lower degree, since $Q$ lowers the degree by $j$. These rank-one operators in degree $j$ span $\operatorname{End}_k S_h(j)$.

Under the identification of $\mathsf Z_{n,n}(V)$ above, the images of these degree-zero elements under the quotient map to $\mathsf Z_{n,n}(V)$ are represented by classes in $\widetilde A_n(V)$ acting by zero modes. At each step $j=0,\dots,n$, we may therefore choose the endomorphisms of $V(j)$ and $M(j)$ independently without changing the action in lower degrees. This proves that the joint zero-mode action is surjective. The domain and codomain have the same dimension by the direct product decomposition, so this action gives the desired isomorphism.

It remains to verify the condition on nonzero homogeneous subspaces. Suppose $W(0)\ne0$ and choose $0\ne w\in W(0)$.
Write $n=7m+r\ge7$ with $0\le r<7$, and suppose that $L(-n)w=0$. If $r>0$, then
\[
 0=L(r)L(-n)w=(r+n)L(-7m)w=2rL(-7m)w .
\]
If $r=0$, the assumption already gives $L(-7m)w=0$. In either case we obtain
\[
 0=L(7m-j)L(-7m)w=(14m-j)L(-j)w=-jL(-j)w
 \qquad(j=1,2).
\]
This in turn gives
\[
 0=L(1)L(-1)w=2L(0)w,\qquad
 0=L(2)L(-2)w=(4L(0)+\tfrac c2)w=\tfrac c2w .
\]
Since $\tfrac c2=\tfrac14\ne0$ in $k$, this contradicts $w\ne0$. Therefore
$0\ne L(-n)w\in W(n)$ for every $n\ge7$. The criterion now shows that $V$ is rational. After placing its top level in degree zero, any irreducible admissible module has a one-dimensional $A(V)$-submodule in that top level. It is therefore an irreducible quotient of $U_0(0)$ or $U_0(4)$, and these induced modules are already irreducible.
\end{proof}

The characters in \eqref{eq:characters} give the following dimensions in low degrees:
\[
\begin{array}{c|rrrrrrrrr}
j & 0 & 1 & 2 & 3 & 4 & 5 & 6 & 7 & 8\\ \hline
\dim_k V(j) & 1 & 0 & 1 & 1 & 1 & 1 & 2 & 2 & 3\\
\dim_k M(j) & 1 & 1 & 1 & 1 & 2 & 2 & 3 & 3 & 4
\end{array}
\]
The positive entries in each column are the sizes of the matrix factors in the corresponding degree. More generally, let $b_{n,d}$ count the occurrences of the positive integer $d$ among the coefficients of both truncated characters, $\operatorname{ch}_V(t)\bmod t^{n+1}$ and $\operatorname{ch}_M(t)\bmod t^{n+1}$. Then for every $n\geq0$, the algebra $\widetilde A_n(V)$ has $b_{n,d}$ factors isomorphic to $\operatorname{Mat}_d(k)$, and
\[
 \dim_k\widetilde A_n(V)=\sum\limits_{d\geq1}d^2 b_{n,d}.
\]
For the truncated characters, only the reciprocal denominator factors with $7m\leq n$ or $49m\leq n$, respectively, need to be expanded. The respective numerator sums are restricted to $E(a)\leq n$ and $E(a)\leq n+\frac94$. The quadratic part of $E(a)$ is positive definite, so each sum uses only finitely many lattice vectors.

In particular, $V(4)$ is spanned by $L(-4)\one$, since $q=0$ gives $L(-2)^2\one=2L(-4)\one$. Applying the translation operator to this same relation of weight $4$ from Dong and Ren \citep{DR} gives the following relation in weight $5$:
\begin{align*}
 L(-1)q
 &=(L(-3)L(-2)+L(-2)L(-3)-6L(-5))\one\\
 &=(2L(-3)L(-2)-5L(-5))\one=0\qquad\text{in }V,
\end{align*}
where the second equality uses $[L(-2),L(-3)]=L(-5)$.
Hence $V(5)$ is spanned by $L(-5)\one$. Since $L(3)L(-5)\one=8\omega\ne0$, the subspace is one-dimensional.

The vectors $e_4$ and $e_2e_1e_0$ in the odd Clifford space both have weight $\frac92$ and relative degree $4$. To check the dimension of the irreducible quotient directly, choose a basis vector $v$ of $M(0)$ and normalize the contravariant form by $(v,v)=1$. The Virasoro commutation relations give the Gram matrix of $L(-4)v$ and $L(-2)^2v$:
\[
 \begin{pmatrix}3&3\\3&1\end{pmatrix}.
\]
Its determinant in $k$ is $1$, so these two vectors are linearly independent in $M(4)$. Together with the table above, this gives $\dim_k M(4)=2$.

Thus the first matrix factor of size two comes from $M(4)$ at $n=4$. The first five algebras are
\begin{gather*}
 \widetilde A_0(V)\cong k^2,\quad
 \widetilde A_1(V)\cong k^3,\quad
 \widetilde A_2(V)\cong k^5,\quad
 \widetilde A_3(V)\cong k^7,\\
 \widetilde A_4(V)\cong k^8\times\operatorname{Mat}_2(k),
 \qquad \dim_k\widetilde A_4(V)=12.
\end{gather*}

\section{Matrix decomposition of \texorpdfstring{$A_n(V)$}{An(V)}}

We continue to use the relative gradings on $V$ and $M$. For homogeneous $a\in V$ and an integer $h$, set
$J_h(a)=a_{\wt(a)-1-h}$ and extend by linearity. On any admissible module, this operator raises degree by $h$.

\begin{theorem}\label{thm:first-order-matrices}
For each $n\geq0$, the following map is a linear isomorphism:
\[
 A_n(V)\longrightarrow
 \bigoplus\limits_{S\in\{V,M\}}
 \bigoplus\limits_{\substack{0\le i,j\le n\\i\equiv j\pmod7}}
 \operatorname{Hom}_k(S(j),S(i)),\qquad
 [a]\longmapsto\bigl(J_{i-j}(a)|_{S(j)}\bigr)_{S,i,j}.
\]
The multiplication on the direct sum is $(XY)_{S,i,j}=X_{S,i,i}Y_{S,i,j}$. The natural surjection onto
$\widetilde A_n(V)$ is the projection onto the diagonal blocks under this isomorphism. In particular,
\[
 \dim_k A_n(V)=
 \sum\limits_{S\in\{V,M\}}\sum\limits_{c=0}^6
 \left(\sum\limits_{\substack{0\le j\le n\\j\equiv c\pmod7}}
             \dim_k S(j)\right)^2 .
\]
\end{theorem}

For the proof, we first identify the components of $A_n(V)$ under $F(u)$ with quotients of $V$. For $r,m\ge0$, put $h=r-m$ and let $B_{r,m}$ be the quotient of $V$ by the subspace spanned by the vectors
\begin{equation}\label{eq:shifted-circle}
 \Res_x x^{-r-m-2-t}(1+x)^{\wt(a)+m}Y(a,x)b,\qquad
 D^{(l)}a-\binom{h-\wt(a)}{l}a
 \quad(t\ge0,\ l\ge1).
\end{equation}
Here $a$ is homogeneous and $b\in V$.

\begin{lemma}\label{lem:shifted-torus-circle}
Let $h\in7\mathbb Z$ and $|h|\le n$, and set $m=\min(n,n-h)$ and $r=m+h$.
The component of $A_n(V)$ on which $F(u)$ acts by $u^h$ is naturally isomorphic to the quotient $B_{r,m}$.
\end{lemma}
\begin{proof}
The component on which $F(u)$ acts by $u^h$ in Corollary~\ref{cor:first-order-summands}
is isomorphic to the quotient of $V$ by the sum of $C_n$ and the subspace spanned by the second family in \eqref{eq:shifted-circle}. In this quotient, write
\[
 H_{a,b}(x)=(1+x)^{\wt(a)+n}[Y(a,x)b].
\]
By the definition of $C_n$, $H_{a,b}(x)$ is a Laurent polynomial of degree at most $2n$.
Let $d=\wt(a)$ and $d'=\wt(b)$ for homogeneous $b$. Write $Y(b,y)a=\sum_\ell v_\ell y^\ell$, so that $v_\ell$ has weight $d+d'+\ell$. By the second family in \eqref{eq:shifted-circle},
\[
 [E(x)v_\ell]=(1+x)^{h-d-d'-\ell}[v_\ell].
\]
Skew symmetry gives $Y(a,x)b=E(x)Y(b,-x)a$. Thus in the quotient,
\[
 [Y(a,x)b]=(1+x)^{h-d-d'}[Y(b,-x/(1+x))a].
\]
Since $1-x/(1+x)=(1+x)^{-1}$, the definition of $H_{a,b}$ gives
\[
 H_{a,b}(x)=(1+x)^{2n+h}H_{b,a}(-x/(1+x)).
\]
For a Laurent monomial $y^\ell$ of $H_{b,a}(y)$, with $\ell\le2n$, the corresponding term on the right is
\[
 (-x)^\ell(1+x)^{2n+h-\ell}.
\]
If $h\ge0$, this term vanishes to order at least $h$ at $x=-1$. Thus $H_{a,b}(x)/(1+x)^h$ is a Laurent polynomial of degree at most $2n-h=r+m$. If $h<0$, the regularity of $H_{b,a}(y)$ at $y=-1$ implies that $H_{b,a}(-x/(1+x))$ is regular at $x=\infty$. Hence $H_{a,b}(x)$ has degree at most $2n+h=r+m$ at infinity. These are the bounds on $(1+x)^{\wt(a)+m}[Y(a,x)b]$ in the first family of \eqref{eq:shifted-circle}. Conversely, those bounds give the relations from $C_n$: for $h\ge0$ multiply by $(1+x)^h$, and for $h<0$ use $r+m\le2n$. Thus the component is naturally isomorphic to $B_{r,m}$.
\end{proof}

Fix $m\ge0$. For $f\in B_{r,m}^*$, use the same symbol for its pullback to $V$.
For homogeneous $a$ and arbitrary $b$, write $R_{a,b}^f(x)$ for the rational function whose expansion is $f(Y(a,x)b)$.
The first family of relations in \eqref{eq:shifted-circle} gives a rational function with possible poles only at $0,-1,\infty$:
$(1+x)^{\wt(a)+m}f(Y(a,x)b)$ is a Laurent polynomial of degree at most $r+m$.
Thus $R_{a,b}^f(x)$ has a pole of order at most $\wt(a)+m$ at $-1$ and degree at most
$r-\wt(a)$ at infinity. Conversely, the bounds on the pole order and degree imply the first family of relations in \eqref{eq:shifted-circle}. The second family of relations in \eqref{eq:shifted-circle} is equivalent to
$F(u)^*f=u^{r-m}f$.

Let $D_m$ be the subspace of $f\in V^*$ satisfying the following condition. For every homogeneous $a$ and every $b\in V$, the rational function $R_{a,b}^f(x)$ exists, has possible poles only at $0,-1,\infty$, and has a pole of order at most $\wt(a)+m$ at $-1$. Its degree at infinity has an upper bound depending only on
$a,f$. The rational function is uniquely determined by its expansion at $x=0$.

\begin{lemma}\label{lem:shifted-regular}
Set $\mathcal T(z)=E_+(z)(-z^{-2})^{L(0)}$, and let $\iota$ denote formal expansion at the indicated point.
The following formula gives $D_m$ the structure of a weak $V$-module:
\[
 (Y_\infty(a,z)f)(b)
   =\iota_{z=0} R_{\mathcal T(z)a,b}^f(z^{-1}-1).
\]
\end{lemma}
\begin{proof}
We follow the construction of Li of regular representations using rational functions \citep{LiRegular}.
Take homogeneous $a,c$ and choose a locality exponent $N$ so that the two ordered products agree after multiplication by $(x-y)^N$.
Multiply further by $(1+x)^{\wt(a)+m}(1+y)^{\wt(c)+m}$. In the first product, fix each mode of $c$ in turn.
By the definition of $D_m$, the degree in $x$ has an upper bound independent of the chosen mode, and multiplication by the polynomial factors preserves the existence of a uniform bound in $x$.
Likewise, fixing each mode of $a$ in the reverse product gives a uniform upper bound on the degree in $y$.
In the expansion of the first product, truncation of $Y(c,y)b$ gives a lower bound on the powers of $y$; in the reverse expansion, truncation of
$Y(a,x)b$ gives a lower bound on the powers of $x$. The common series obtained after multiplication by the factors above is therefore a Laurent polynomial
$P(x,y)$. Equivalently, the two products are expansions of
\[
 \mathcal R(x,y)=
 \frac{P(x,y)}
 {(x-y)^N(1+x)^{\wt(a)+m}(1+y)^{\wt(c)+m}}
\]
in the two orders of formal expansion. To obtain the iterate expansion, set $x=y+\xi$ and apply weak associativity after multiplication by $(y+\xi)^l$
(with $l$ a truncation exponent for $a,b$) to obtain the same factor times
$f(Y(Y(a,\xi)c,y)b)$. Since $(y+\xi)^l$ is invertible in $k((y))[[\xi]]$, the iterate is the expansion of $\mathcal R(y+\xi,y)$ at $\xi=0$.

In the expansion of the denominator at $x=\infty$,
$(x-y)^{-N}=x^{-N}\sum\limits_{j\ge0}\binom{N+j-1}{j}y^j x^{-j}$.
For any fixed power of $x^{-1}$, the upper bound on the degree of $P$ in $x$ limits the range of $j$.
The resulting coefficient therefore has a pole of order at most $\wt(c)+m$ at $y=-1$ and a degree bound at $y=\infty$ independent of $b$.
On substituting $x=z^{-1}-1$, each coefficient of $z$ still involves only finitely many coefficients of $x^{-1}$. For homogeneous $a$, $L(1)^{(l)}a=0$ for $l>\wt(a)$, since this operator lowers weight by $l$. Hence $\mathcal T(z)a$ is a finite Laurent polynomial with vector coefficients, and the same estimates apply to each term. It follows that $Y_\infty$ satisfies truncation and that its coefficients preserve $D_m$.

To verify the Jacobi identity, replace $a,c$ in $\mathcal R$ by $\mathcal T(z_1)a,\mathcal T(z_2)c$, respectively, and set $x=z_1^{-1}-1,\ y=z_2^{-1}-1$. The denominator then involves only powers of
$z_i,1-z_i,z_1-z_2$. The dual action reverses the order of the operators. For example, the pairing with
$Y_\infty(a,z_1)Y_\infty(c,z_2)$ uses the expansion at $z_2=0$ first,
which corresponds to the expansion at $y=\infty$ of the reverse product in the original variables. The preceding estimates justify extracting each pair of coefficients by working first in the inner variable and then in the outer variable. Reversing the order gives the other expansion of the same rational function.
Near the diagonal, set $z_1=z_2+z_0$. Möbius covariance gives
\[
 \mathcal T(z_2)Y(a,z_0)c
   =Y\bigl(\mathcal T(z_1)a,z_1^{-1}-z_2^{-1}\bigr)\mathcal T(z_2)c .
\]
Thus the expansion of the same function at $z_0=0$ is precisely the pairing with the iterate
$Y_\infty(Y(a,z_0)c,z_2)$.
To see that the three expansions satisfy the Jacobi identity, write the transformed function as
$(z_1-z_2)^{-N}G(z_1,z_2)$, where $G$ has poles only in the individual variables.
Multiply the basic identity for formal delta functions by $z_0^{-N}G(z_1,z_2)$.
In the term containing $\delta((z_1-z_2)/z_0)$, the factor $z_0^{-N}$ becomes the expansion of
$(z_1-z_2)^{-N}$ in nonnegative powers of $z_2/z_1$; in the term containing $\delta((z_2-z_1)/(-z_0))$,
it becomes the expansion of the same negative power in nonnegative powers of $z_1/z_2$.
In the iterate term, substitute
$G(z_2+z_0,z_2)$ for $G(z_1,z_2)$ and retain the factor $z_0^{-N}$.
The three terms thus recover the two product expansions and the iterate. The expansions of negative powers use the integer binomial coefficients
$\binom{-N}{j}=(-1)^j\binom{N+j-1}{j}$, so no division by a factorial is needed. The vacuum property follows directly from the definition.
\end{proof}

\begin{lemma}\label{lem:shifted-omega}
For $f\in D_m$, the following two conditions are equivalent:
\begin{enumerate}
 \item For every homogeneous $a$ and arbitrary $b$, the degree of $R_{a,b}^f(x)$ at infinity is at most $r-\wt(a)$.
 \item $f\in\Omega_r(D_m)$, where the action is given by $Y_\infty$.
\end{enumerate}
Moreover, $D_m^{\mathrm{gr}}=\bigoplus_{r\ge0}B_{r,m}^*$ is an admissible module under $Y_\infty$, with $B_{r,m}^*$ in degree $r$.
\end{lemma}
\begin{proof}
Let $\wt(a)=d$. In $\mathcal T(z)a$, the vector
$L(1)^{(l)}a$ with coefficient $(-1)^d z^{l-2d}$ has weight $d-l$. By condition 1, after substituting $x=z^{-1}-1$, the corresponding rational function has no power of $z$ below $d-l-r$. Multiplication by $z^{l-2d}$ gives the lower bound $-r-d$ required for the mode truncation in condition 2. Conversely, the $l$th term of $\mathcal T(z)^{-1}a$ is a vector of weight $d-l$
multiplied by a scalar and $z^{2d-l}$. If condition 2 holds, the lowest power of $z$ in each
$Y_\infty(L(1)^{(l)}a,z)f$ is at least $-r-(d-l)$; after multiplication by the indicated power of $z$, it is at least $d-r$. The identity
$\iota_{z=0}R_{a,b}^f(z^{-1}-1)=(Y_\infty(\mathcal T(z)^{-1}a,z)f)(b)$
then gives condition 1.

If $a_j$ is a mode that raises degree by $e=\wt(a)-j-1$, it maps $\Omega_r$ into
$\Omega_{r+e}$, which is understood to be zero for negative indices. Indeed, choose $l\ge0$ such that
$a_i w=0$ for $i\ge l$. Multiply the weak associativity identity by $x_0^{q-l}x_2^s$ and take both residues to obtain
\[
 \sum\limits_{i\ge0}(-1)^i\binom{q-l}{i}a_{q-i}c_{s+i}w
 =\sum\limits_{j=0}^{l}\binom{l}{j}
       (a_{q-l+j}c)_{s+l-j}w .
\]
Truncation of $c_{s+i}w$ allows us to use descending induction on $s$ to express the first term on the left as a sum of single modes of the same total degree.
Successively combining the last two modes gives the analogous assertion for any finite product. Consequently, a product of total degree less than $-r$ annihilates
$\Omega_r$. If $r+e<0$, this applies to the single mode $a_j$.

Finally, $F(u)$ changes $x$ to $ux+u-1$, so the inverse coordinate $z$ is sent to $z/u$.
Together with $u^{L(0)}\mathcal T(z)=\mathcal T(z/u)u^{-L(0)}$, this gives
\[
 Y_\infty(a,z)F(u)^* =F(u)^*Y_\infty(u^{-L(0)}a,z/u).
\]
This equality holds for each coefficient in the expansion at $u=1$. If $F(u)^*f=u^{r-m}f$, comparison of mode coefficients shows that a mode of degree $e$ maps the subspace of character $u^{r-m}$ into that of character $u^{r+e-m}$. The distinct Laurent monomials $u^{r-m}$ are linearly independent, so the sum of these subspaces is direct.
Together with the characterization of $\Omega_r$ above, this gives the module structure and integer grading of $D_m^{\mathrm{gr}}$.
\end{proof}

\begin{lemma}\label{lem:shifted-dual}
The space $\mathcal B_m=\bigoplus_{r\ge0}B_{r,m}$ is an admissible $V$-module generated by the vacuum class $[\one]$ in degree $m$.
For homogeneous $a\in V$, $[b]\in B_{s,m}$, and $f\in B_{r,m}^*$, the action is given by
\begin{equation}\label{eq:shifted-module-action}
 \langle f,Y_{\mathcal B_m}(a,z)[b]\rangle
   =z^{r-s-\wt(a)}[z^{r-s-\wt(a)}]\iota_{z=\infty}R_{a,b}^f(z-1).
\end{equation}
\end{lemma}
\begin{proof}
By Lemma~\ref{lem:shifted-omega}, $D_m^{\mathrm{gr}}$ is a lower-truncated $V$-module with an integer grading. The Möbius structure of $V$ is given by Lemma~\ref{lem:vir-mobius-seven}. By the contragredient module construction of Griffin \citep{Griffin} over the base field, the graded dual
$\bigoplus_{r\ge0}(B_{r,m}^*)^*$ is a $V$-module with the action
\[
 \bigl(Y_{(D_m^{\mathrm{gr}})'}(a,z)\ell\bigr)(f)=\ell\bigl(Y_\infty(\mathcal T(z)a,z^{-1})f\bigr).
\]
Here $\ell$ lies in the graded dual. No finite-dimensionality assumption is needed on the homogeneous subspaces.
The natural evaluation map $B_{r,m}\to (B_{r,m}^*)^*$ is injective.

Since $L(1)^{(j)}$ lowers weight by $j$, we have
$u^{L(0)}E_+(v)u^{-L(0)}=E_+(v/u)$. It follows that
\[
 \mathcal T(z^{-1})\mathcal T(z)=
 E_+(z^{-1})E_+\bigl(z/(-z^2)\bigr)(-z^2)^{L(0)}(-z^{-2})^{L(0)}
 =E_+(z^{-1})E_+(-z^{-1})=1 .
\]
Interchanging $z,z^{-1}$ gives the identity in the opposite order. Substituting $\mathcal T(z)a$ into the formula for $Y_\infty$ at $z^{-1}$ gives the expansion of $R_{a,b}^f(z-1)$ at infinity. Evaluation on the degree-$s$ component selects the coefficient at $z^{r-s-\wt(a)}$, since $f$ is in degree $r$. This gives \eqref{eq:shifted-module-action}. For each target degree $r$,
$(1+x)^{\wt(a)+m}[Y(a,x)b]$ is a Laurent polynomial with coefficients in $B_{r,m}$.
Substitute $x=z-1$ term by term and divide by $z^{\wt(a)+m}$. Each coefficient of $z$ is then a finite linear combination of vectors in $B_{r,m}$.
For homogeneous $a$, each mode of $Y_{\mathcal B_m}(a,z)$ sends each homogeneous subspace into one homogeneous subspace. Hence the evaluation subspace $\mathcal B_m$ is stable under the contragredient action and inherits the Jacobi identity.

Set $b=\one$. The second family of relations in \eqref{eq:shifted-circle} gives
$R_{a,\one}^f(z-1)=z^{r-m-\wt(a)}f(a)$.
It follows that $J_{r-m}(a)[\one]=[a]$ in $B_{r,m}$. Thus the vacuum class in degree $m$ generates $\mathcal B_m$.
\end{proof}

\begin{proof}[Proof of Theorem~\ref{thm:first-order-matrices}]

\emph{Identification of the matrix blocks.}
For $S\in\{V,M\}$ and $0\le d\le m$, take $v\in S(d)$ and
$\lambda\in S(d+r-m)^*$, and extend $\lambda$ by zero on the other relative degrees.
Subspaces of negative degree are understood to be zero. The module Jacobi identity identifies
\[
 \lambda\bigl(Y_S(Y(a,x)b,1)v\bigr)
\]
with the iterate expansion at $x=0$ of the matrix coefficient $\lambda(Y_S(a,x+1)Y_S(b,1)v)$.
The grading determines the evaluation: for each state in the iterate, only the mode sending $v$ to the target degree contributes.
Locality gives a common rational function for the two ordered products at $x+1$ and $1$.
At $x=-1$, truncation of $Y_S(a,x+1)v$ gives the pole bound $\wt(a)+d\le\wt(a)+m$;
at infinity, the degree selected by $\lambda$ gives the bound $d+r-m-\wt(a)\le r-\wt(a)$.
For homogeneous $b$, the coefficient of $z^{r-m-\wt(b)-l}$ in $Y_S(D^{(l)}b,z)=\partial_z^{(l)}Y_S(b,z)$ gives
\[
 J_{r-m}(D^{(l)}b)=\binom{r-m-\wt(b)}{l}J_{r-m}(b).
\]
This gives the second family of relations in \eqref{eq:shifted-circle}. Thus
$[b]\mapsto J_{r-m}(b)|_{S(d)}$ is well defined on $B_{r,m}$.
For a source in $B_{s,m}$ and target in $B_{r,m}$, take the coefficient of $z^{r-s-\wt(a)}$ after substituting $x=z-1$ in the matrix coefficient and expanding at infinity. In the ordered product, $J_{s-m}(b)$ sends $S(d)$ into $S(d+s-m)$, and the selected mode of $a$ then sends it into $S(d+r-m)$. By \eqref{eq:shifted-module-action}, the maps together define a homomorphism of graded $V$-modules
\[
 \mathcal B_m\longrightarrow
 \bigoplus\limits_{S\in\{V,M\}}\bigoplus\limits_{0\le d\le m}
       \bigoplus\limits_{r\ge0}\operatorname{Hom}_k(S(d),S(d+r-m)).
\]
Write this homomorphism as $\varphi:\mathcal B_m\to T$, where $T$ denotes the right-hand side and $V$ acts on the target of each
$\operatorname{Hom}$. For $r=m$, the relations in \eqref{eq:shifted-circle} give $B_{m,m}=\widetilde A_m(V)$. Since $J_0(b)=o(b)$, the restriction to this homogeneous subspace is the joint zero-mode action of Theorem~\ref{thm:rational}, hence $\varphi|_{B_{m,m}}:B_{m,m}\xrightarrow{\sim}T(m)$. For each nonzero $S(d)$, the target module $S$ is generated by $S(d)$, so
\[
 T=\langle T(m)\rangle_V=\langle\varphi(B_{m,m})\rangle_V=\varphi(\mathcal B_m).
\]
Rationality gives a graded direct sum decomposition $\mathcal B_m=\ker\varphi\oplus B'$. Since $\varphi$ is injective in degree $m$,
$\mathcal B_m(m)\subseteq B'$. Lemma~\ref{lem:shifted-dual} then gives
\[
 \mathcal B_m=\langle \mathcal B_m(m)\rangle_V\subseteq B',
 \qquad \ker\varphi=0.
\]
Hence $\varphi$ is an isomorphism. Taking $r,m$ as above for each $h\in7\mathbb Z$ with $|h|\le n$ gives the linear isomorphism in the theorem.

Finally, fix $0\le i,j\le n$ and consider the block from $S(j)$ to $S(i)$. Set $h=i-j$.
For homogeneous $a$, write
\[
 P(x)=(1+x)^{\wt(a)+n}\bigl.J_h(Y(a,x)b)\bigr|_{S(j)} .
\]
By the degree bound above, $P(x)$ is a Laurent polynomial of degree at most $2n$.
In the expansion of $P(z-1)$ at infinity, $x^{n+t}$ contributes $(-1)^t\binom{n+t}{n}$ to the coefficient of $z^n$
($0\le t\le n$); terms of degree below $n$ make no contribution.
That coefficient is therefore $J_h(a*_n b)|_{S(j)}$. On the other hand, the ordered product expansion above identifies it with the coefficient of $z^n$ in
$z^{\wt(a)+n}Y_S(a,z)Y_S(b,1)$ from degree $j$ to degree $i$, namely
$o(a)|_{S(i)}J_h(b)|_{S(j)}$. This gives the multiplication and the dimension formula.
\end{proof}

The first nonzero blocks between distinct degrees occur when $n=7$. The two directions $0\to7$ and $7\to0$ each contribute
$\dim_k V(7)+\dim_k M(7)=5$. Thus $\dim_k\widetilde A_7(V)=43$ and
$\dim_k A_7(V)=53$, and the kernel of the natural surjection has dimension $10$.

The generators in \eqref{eq:zhu-defining-subspaces} and the product $*_n$ commute with extension of scalars. Thus the matrix decomposition of $A_n(V)$ holds over $\overline k$.
The two irreducible highest-weight modules have one-dimensional top levels, and the contravariant form in each degree remains nondegenerate after scalar extension.
The extended modules are still generated by their top levels. A proper graded submodule has zero intersection with the top level; the contravariant form makes it orthogonal to the whole module, so it is zero. The argument with the component of highest degree then gives irreducibility as weak modules over $\overline k$. In particular, the extended vacuum module is simple. Induction from degree zero commutes with this field extension
\citep{Griffin}, and the condition in Theorem~\ref{thm:rational} for sufficiently large degrees also holds over $\overline k$.
Thus $V_{\overline k}$ is rational. At $n=7$, the multiplication of the matrix blocks shows that $A_7(V_{\overline k})$ has a nonzero ideal whose square is zero and has no right identity. For the nonnegative parameters used in the proof of Ren \citep{Ren}, this gives a counterexample to the right identity in his Theorem 3.2 and to the implication from rationality to semisimplicity of all $A_n(V)$ in his Theorem 4.4.

An explicit element of the kernel of $A_7(V)\to\widetilde A_7(V)$ is the class of $a=D^{(7)}\omega+\omega$. Since $\binom{-2}{7}=-1$ in $k$, its image in $\widetilde A_7(V)$ is zero, while the map $\lambda$ of Proposition~\ref{prop:first-order-boundary} sends $a$ to $L(-7)\one\ne0$. In the matrix decomposition, $[a]$ has zero diagonal blocks, so $[a]*_7[b]=0$ for every $b\in V$.

\end{document}